\documentclass[a4paper,reqno,12pt]{amsart}
\usepackage{amsmath}

\usepackage[colorlinks=true,
            linkcolor=blue,
            citecolor=blue,
            urlcolor=blue]{hyperref}
            
\usepackage{amssymb}
\usepackage{caption}
\usepackage{ifthen}
\usepackage{float}
\usepackage{graphicx}
\usepackage{graphicx}
\usepackage{subcaption}
\usepackage{comment}
\usepackage{float}
\usepackage{mathrsfs}
\usepackage[notcite, notref]{showkeys}
\usepackage{cite}
\usepackage{amsfonts}
\usepackage{amscd}
\usepackage{amsxtra}
\usepackage{color}
\usepackage{enumerate}
\usepackage{enumitem}

\numberwithin{equation}{section}
\newtheorem{theorem}{Theorem}[section]
\newtheorem{lemma}[theorem]{Lemma}
\newtheorem{corollary}[theorem]{Corollary}
\newtheorem{proposition}[theorem]{Proposition}

\newtheorem{definition}[theorem]{Definition}

\theoremstyle{definition}
\newtheorem{remark}[theorem]{Remark}

\newtheorem{example}[theorem]{Example}

\numberwithin{equation}{section}

\newcounter{alphabet}
\newcounter{tmp}
\newenvironment{Thm}[1][]{\refstepcounter{alphabet}%
	\bigskip%
	\noindent%
	{\bf Theorem \Alph{alphabet}}%
	\ifthenelse{\equal{#1}{}}{}{ (#1)}%
	{\bf .} \itshape}{\vskip 8pt}


\begin{document}

\author[Vibhuti Arora]{Vibhuti Arora}
	\address{Vibhuti Arora, Department of Mathematics, National Institute of Technology Calicut, 673 601, India.}
	\email{vibhuti@nitc.ac.in}
    \author[M. Vinayak]{M. Vinayak }
	\address{M. Vinayak, Department of Mathematics, National Institute of Technology Calicut, 673 601, India.}
	\email{vinayak\_p220286ma@nitc.ac.in}
\begin{abstract}
The present paper investigates the univalence property and the existence of Landau-type results for specific families of harmonic functions defined in the unit disk $\mathbb{D}:=\{z \in \mathbb{C}:|z|<1\}$, associated with certain integral operators. Since the univalence of the classical Alexander operator has been studied extensively, we begin by considering its natural generalization, namely the Bernardi operator.  In particular, we construct a univalent close-to-convex harmonic function in $\mathbb{D}$, associated with the Bernardi operator, and further establish certain Landau-type theorems for the same operator. In addition, we establish several versions of the Landau theorems for the Ces\`aro, Volterra, and Hornich operators under suitable conditions. Our approach is based on a unified hypothesis regarding the coefficient bounds of the analytic and coanalytic parts of the associated harmonic function. Several of the results obtained in this paper are sharp. The present work broadens the scope of Landau-type theory for classical operators in the setting of harmonic functions.
	\end{abstract}
	\title[Landau-type theorems for certain integral operators]
	{Landau-type theorems for harmonic functions associated with certain integral operators}

	\newcommand{\D}{{\mathbb D}}
	\newcommand{\C}{{\mathbb C}}
	\newcommand{\real}{{\operatorname{Re}\,}}
	\newcommand{\Log}{{\operatorname{Log}\,}}
	\newcommand{\Arg}{{\operatorname{Arg}\,}}
	\newcommand{\ds}{\displaystyle}
	

	\maketitle
	\section{Introduction}
    
The theory of harmonic functions is a fundamental tool in complex analysis and plays a significant role in the analysis of partial differential equations.
Recall that a complex-valued function $f=u+iv$ is said to be {\em harmonic} in $\mathbb{D}$ if $u$ and $v$ are real harmonic in $\mathbb{D}$. It is equivalent to saying that 
\begin{equation}\label{lap}
    \Delta f= \Delta u + i \Delta v=  \dfrac{4 \partial^2 f}{\partial z \partial \bar{z}}=0,
\end{equation}
where 
\begin{equation*}
 \Delta = \dfrac{\partial ^2 }{\partial x^2} + \dfrac{\partial ^2 }{\partial y^2}, ~   f_z=\dfrac{\partial f}{\partial z}= \dfrac{1}{2}(f_x-if_y), ~ \text{and} ~   f_{\bar{z}}=\dfrac{\partial f}{\partial \bar{z}}= \dfrac{1}{2}(f_x+if_y).
\end{equation*}
For a harmonic function $f$ defined in $\mathbb{D}$ with $f(0)=0$, we have the canonical representation given by
\begin{equation}\label{fharmonic}
    f(z)=h(z)+\overline{g(z)}=\sum_{k=1}^\infty a_k z^k+\sum_{k=1}^\infty\overline{b_k z^k}, \quad z \in \mathbb{D}.
\end{equation}
Recall the following notation for a harmonic function $f$ in $\mathbb{D}$ given by
\begin{equation*}
    \lambda_f(z):= \min \{f_z(z)+e^{-2i\theta }f_{\bar{z}}(z): \theta \in [0,2\pi]\}=||f_z(z)|-|f_{\overline{z}}(z)||=||h'(z)|-|g'(z)||,
\end{equation*}
and 
\begin{equation*}
 \Lambda_f(z):= \max \{f_z(z)+e^{-2i\theta }f_{\bar{z}}(z): \theta \in [0,2\pi]\}=|f_z(z)|+|f_{\overline{z}}(z)|=|h'(z)|+|g'(z)|.
\end{equation*}
For $f=h+\overline{g}$ in $\mathbb{D}$, the corresponding Jacobian $J_f$ given by $J_f(z):=|h'(z)|^2-|g'(z)|^2$.
If $J_f\geq 0$ in $\mathbb{D}$, then we say $f$ is {\em sense preserving} and if $J_f \leq 0$ in $\mathbb{D}$, then we say $f$ is {\em sense reversing} in $\mathbb{D}$.
Hence, for a sense-preserving harmonic function, we can write $J_f=\lambda_f \Lambda_f$.

\medskip

A function $f$ is said to be {\em univalent} in a domain $\Omega \subseteq \mathbb{C}$, if for distinct points $z$ and $w$ in $\Omega$, then we have $f(z) \neq f(w)$, and $f$ is said to be {\em locally univalent} at a point $z_0$ in $\mathbb{D}$, if there exists a neighborhood $\Omega_{z_0}$ of $z_0$ such that $f$ is univalent in $\Omega_{z_0}$. For an analytic function, local univalence at $z_0$ is characterized by a non-zero derivative at $z_0$.
Similarly, the univalence of harmonic functions ensures that the Jacobian $J_f\neq 0$. From a geometric perspective, the univalent nature of harmonic functions provides orientation-preserving or reversing homeomorphisms between domains, making them a fundamental tool in quasiconformal theory. Moreover, a univalent harmonic function defined in $\mathbb{C}$ has the form $f(z)=a\overline{z}+bz+c$, where $|a|<|b|$, and it is observed that such functions map lines onto lines and ellipses onto ellipses. Univalent analytic and harmonic functions arise naturally in several mathematical contexts, including potential theory, elasticity theory, and minimal surface theory. Recently, using the univalence of harmonic functions, a method for solving certain Euler equations has been developed in \cite{AL12}. A detailed study of univalent harmonic functions can be seen in \cite{CL84}.

\medskip

For a univalent function $f$ defined in $\mathbb{D}$, one can see that the image domain $f(\mathbb{D})=\Omega$ is conformally equivalent to $\mathbb{D}$, and such domains $\Omega$ we refer to as {\em univalent domains}. As a consequence of the well-known Riemann mapping theorem, every simply connected domain properly contained in $\mathbb{C}$ is a univalent domain. In the case of analytic functions, the class $\mathcal{S}$ of univalent functions defined in $\mathbb{D}$ with $f(0)=0=f'(0)-1$ is one of the fundamental classes of univalent functions in $\mathbb{D}$. The Koebe function $k$ defined by 
   \begin{equation}\label{koebe}
       k(z):=\dfrac{z}{(1-z)^2}=z+\sum_{k=2}^\infty kz^k, \quad z \in \mathbb{D},
   \end{equation}
   whose image set is $\mathbb{C}\setminus (-\infty,-1/4]$ is an important function in $\mathcal{S}$. For a function $f \in \mathcal{S}$, the Koebe one-quarter theorem asserts the existence of a univalent disk of radius $1/4$ contained in $f(\mathbb{D})$ and the constant $1/4$ is maximum for the function $k$. This interesting result not only highlights the geometric richness of univalent functions but also produces a natural question: under suitable hypotheses, can one guarantee that a function is univalent in a smaller disk, and if so, can one estimate the size of the disk contained in the image domain? The origin of the Landau theorem dates back to the inspiring work of Bloch, who established the celebrated Bloch's theorem, which states that the image of any normalized analytic function defined in $\mathbb{D}$ contains a univalent disk. 
  In 1929, Landau \cite{LA29} weakened the assumptions, and the following remarkable result was obtained. (See \cite{CH00} also).
  
  \begin{Thm}
     For $m>1$, let $f$ be an analytic function defined in $\mathbb{D}$ with $f(0)=0=f'(0)-1$ and $|f(z)|<m$ for all $z \in \mathbb{D}$. Then $f$ is univalent in the disk $\mathbb{D}_{r_m}$ and $f(\mathbb{D}_{r_m})$ contains the disk $\mathbb{D}_{R_m}$, where
     \begin{equation*}
         r_:=m-\sqrt{m^2-1}, ~ \text{and} ~ R_m:=mr_m^2.
     \end{equation*}
     The radii $r_m$ and $R_m$ is sharp for the function $f(z)=\dfrac{mz(1-mz)}{m-z}$.
  \end{Thm}
  
  One of the well-known results regarding the univalence of analytic functions was given by Noshiro and Warschawski \cite[Theorem 2.16]{DU83}, who showed that the condition $\real f'(z)>0$ for all $z \in \mathbb{D}$ gives a sufficient condition for the univalence of $f$ in $\mathbb{D}$. An interesting consequence of this result is that for an analytic function $f$ to be univalent, it suffices to show that $f$ is close-to-convex in $\mathbb{D}$. 
 Among the subclasses of  $\mathcal{S}$, the class $\mathcal{S}^*$ of starlike functions and the class $\mathcal{C}$ of convex functions gained more attention due to their rich geometric structure and analytic characterizations. An intimate relationship between these two classes was established by Alexander, who proved that the Alexander transform $\mathscr{A}f$ (which will be discussed in the coming sections) applied to functions in $\mathcal{S}^*$ is contained in the class $\mathcal{C}$. Since $\mathcal{C} \subset \mathcal{S}^*$,  the Alexander transform preserves the starlikeness of analytic functions. Hence, the natural question is whether the Alexander transform preserves the univalence of analytic functions, and from \cite[pp. 257]{DU83}, we can see that if we take $f(z)=z(1-iz)^{i-1}$, then $f$ is a univalent function in $\mathbb{D}$. In contrast, the corresponding $\mathscr{A}f$ is not univalent in $\mathbb{D}$. This motivated research in the direction of finding sufficient conditions for the preservation properties of the Alexander transform and related integral operators. Among the most notable are the Bernardi, Ces\`aro, and various Volterra-type integral operators. See \cite{K25, KS20, KU20, SA24} and the references therein for further developments in this area.

\medskip

Over the years, the theory of planar harmonic functions has witnessed remarkable developments in connection with geometric function theory, and several advancements have significantly contributed to the theory of univalence of harmonic functions.  In particular, the Landau-type theorems for harmonic functions received increased attention among researchers.
   Chen et al. \cite{CH00} first extended this study to the class of bounded harmonic functions on $\mathbb{D}$. As the results were not sharp, several improvements were made in this case, yielding better constants in \cite{DO04} and \cite{GR06}.  Further details regarding recent works related to Landau-type theorems for harmonic functions can be seen in \cite{ LI09,  LI124, ZH13}.  
   While there are a number of research articles dealing with the univalence and other geometric properties associated with certain integral operators (see \cite{AH07, JA03, AR20}), considerably fewer results are available concerning the quantitative estimates, specifically in the direction of the Landau theorem. Finding the explicit radius of univalence of harmonic analogs of specific classical integral operators, therefore, represents a natural extension of the classical theory and develops further insight into the relation between harmonic functions and operator theory. 
   Recently, in \cite{GU25}, a Landau-type theorem for the linear differential operator $zf_z-\overline{z}f_{\overline{z}}$ acting on the class of bounded harmonic functions is extensively studied. Motivated by this, the present work continues this line of research by investigating the Landau-type theorems associated with certain classical integral operators acting on harmonic functions. All the definitions of harmonic analog of operators are defined by adapting the existing definition for the Ces\`aro operator applied on harmonic functions (See \cite{HU25}).
   
   \medskip
   
   The paper is organized as follows. Section 2 is devoted to the fundamental definitions of the integral operators we are dealing with and establishes certain properties relating operators to univalence. Specific results which are helpful in proving our main theorems are discussed in Section 3. 
   In Section 4, we provide statements of our main results and their immediate consequences. We conclude our study by giving proofs of our main results in Section 5.

   \section{Classical Operators and their Properties}
   In this section, we recall some fundamentals of certain classical operators acting on analytic functions, and we later define their harmonic analogs in each case. In addition, specific notations and basic properties associated with the operators are established. We begin with the well-known Bernardi operator.
     \subsection{The Bernardi operator}
  As the univalence of the Alexander transform \cite{AL15} is crucial in geometric function theory, our study on the univalence behavior of classical operators starts with the Bernardi operator $\mathscr{B}_\lambda$, which is a natural generalization of the Alexander operator. We have seen that the Alexander transform of univalent functions need not be univalent again. However, Ponnusamy \cite{PO96} obtained certain conditions under which the Alexander transform of particular subclasses of $\mathcal{S}$ is univalent and starlike.  Although several studies in the literature have examined sufficient conditions for the preserving properties of the Alexander operator, results concerning the size of the univalent disks associated with the Alexander operator have not been studied systematically. Here, we consider a natural generalization of the Alexander transform, called the Bernardi transform, which is defined as follows: for $\lambda>-1$, the {\em Bernardi Integral operator} is defined as
\begin{equation*}
    \mathscr{B}_\lambda f(z):= \dfrac{\lambda+1}{z^\lambda} \int_0^z t^{\lambda-1} f(t) dt, \quad z \in \mathbb{D},
\end{equation*}
where $f$ is an analytic function defined in $\mathbb{D}$ with the series of the form
\begin{equation}\label{ftaylor}
    f(z)=\sum_{k=1}^\infty a_k z^k.
\end{equation} A simple observation yields the series expansion for $\mathscr{B}_\lambda f$, which is given by
\begin{equation*}
    \mathscr{B}_\lambda f(z)=\sum_{k=1}^\infty \dfrac{\lambda+1}{\lambda+k} a_k z^k, \quad z\in \mathbb{D}.
\end{equation*}
It can be easily seen that  $\mathscr{B}_0=\mathscr{A}$, and $\mathscr{B}_1=\mathscr{L}$, where $\mathscr{A}$ is the {\em Alexander operator} given by
\begin{equation*}
    \mathscr{A}f(z):= \int_0^z \dfrac{f(t)}{t} dt=\sum_{k=1}^\infty \dfrac{a_k}{k} z^k \quad z \in \mathbb{D},
\end{equation*}
and $\mathscr{L}$ is the {\em Libera operator} \cite{LI65} given by
\begin{equation*}
    \mathscr{L}f(z):=\dfrac{2}{z}\int_0^z f(t) dt= \sum_{k=1}^\infty \dfrac{2a_k}{k+1} z^k, \quad z \in \mathbb{D}.
\end{equation*}
  Similar to the Alexander transform, the Libera operator also fails to preserve univalency. This can be seen from the function $g$ defined by $g(z)=(1-ai)^{-1}((1-z)^{ai-1}-1)$ for a fixed $0<a\leq 1$, which is shown in \cite{CA79} that even though $g$ is univalent in $\mathbb{D}$, its Libera transform $\mathscr{L}g$ is not univalent in $\mathbb{D}$. Miller and Mocanu \cite{MI02} obtained certain sufficient conditions for the univalence and starlikeness of the Libera transform of certain analytic functions. These observations motivate us to study the univalence of these integral operators.
For that, we define the Bernardi transform of a harmonic function as follows.
\begin{definition}\label{D1BER}
    Let $f=h+\overline{g}$ be a harmonic function in $\mathbb{D}$ with the series representation \eqref{fharmonic} in $\mathbb{D}$. Then for $\lambda>-1$, the harmonic Bernardi operator $\mathscr{B}_\lambda$ is defined by
    \begin{align}
       \nonumber \mathscr{B}_\lambda f(z)&:= (\lambda+1)\bigg(\dfrac{1}{z^\lambda}\int_0^z t^{\lambda-1} f(t)dt +\overline{\dfrac{1}{z^\lambda}\int_0^z t^{\lambda-1}g(t)dt}\bigg), \quad z \in \mathbb{D} \\
        & ~= \sum_{k=1}^\infty \dfrac{\lambda+1}{\lambda+k} a_k z^k +\overline{\sum_{k=1}^\infty \dfrac{\lambda+1}{\lambda+k} b_k z^k}.
    \end{align}
\end{definition}

\medskip
Observe that if we take $f(z)=z$, then  $\mathscr{A}f=f$. 
Since $\mathscr{B}_\lambda$ is a generalization of $\mathscr{A}$, it is interesting to study functions $f$ satisfying $\mathscr{B}_\lambda f=\sigma f$, where $\sigma$ is some scalar. Hence, we make the following interesting observation in this direction. In fact, the following proposition characterizes univalent functions satisfying $\mathscr{B}_\lambda f=\sigma f$.

\begin{proposition}\label{P1BER}
Let $\lambda>-1$ and $f\neq 0$ be a harmonic function defined in $\mathbb{D}$ of the form \eqref{fharmonic} such that $\mathscr{B}_\lambda f=\sigma f$ for some $\sigma \neq 0 \in \mathbb{C}$. Then $f$ is univalent in $\mathbb{D}$ if and only if $f$ is of the form $f(z)=az+\overline{bz}$, for all $z \in \mathbb{D}$
with $|a|\neq|b|$ and $\sigma=1$.
\end{proposition}
\begin{proof}
Observe that $\mathscr{B}_\lambda f=\sigma f$ implies
    \begin{equation*}
     \sum_{k=1}^\infty \dfrac{\lambda+1}{\lambda+k}a_k z^k +\overline{ \sum_{k=1}^\infty \dfrac{\lambda+1}{\lambda+k}b_k z^k}   =\sigma \bigg(\sum_{k=1}^\infty a_k z^k+\overline{\sum_{k=1}^\infty b_k z^k}\bigg).
    \end{equation*}
    Thus for all $k\geq 1$, we have
    \begin{equation*}
        \bigg(\dfrac{\lambda+1}{\lambda+k}-\sigma\bigg)a_k=0, ~ \text{and} ~  \bigg(\dfrac{\lambda+1}{\lambda+k}-\sigma\bigg)b_k=0.
    \end{equation*}
    Since $f$ is non-zero, there exists $m \in \mathbb{N}$ such that either $a_m \neq 0$ or $b_m \neq 0$. In this case, we have
    \begin{equation*}
        \sigma =\dfrac{\lambda+1}{\lambda+m}.
    \end{equation*} Consequently, we have $a_k=0$ and $b_k=0$, for all $k \neq m$, and thus $f(z)=a_m z^m+\overline{b_m z^m}$, for $z \in \mathbb{D}$. Now assume $f$ is univalent in $\mathbb{D}$, which gives the Jacobian $J_f(z)\neq 0$ on $\mathbb{D}$. But, it is easy to observe that $J_{f} (0)=0$, for all $m>1$, which implies $m=1.$ That is, $\sigma=1$ and the corresponding function $f$ is given by $f(z)=az+\overline{bz}$, where $|a|\neq |b|$.

   \medskip
   
   Conversely, if $f$ is of the form $f(z)=az+\overline{bz}$, for $z \in \mathbb{D}$ with $|a|\neq|b|$, then for $z,w \in \mathbb{D}$, $f(z)=f(w)$ implies $a(z-w)+\overline{b(z-w)}=0$. Thus we have
   \begin{equation*}
       0=|a(z-w)+\overline{b(z-w)}| \geq |z-w|||a|-|b||,
   \end{equation*}which conclude that $f$ is univalent in $\mathbb{D}$. If we take $\sigma=1$, clearly we have $\mathscr{B}_\lambda f =\sigma f$. This completes the proof.
\end{proof}
\subsection{The Ces\`aro operator} 
An infinite series $\sum_{k=0}^\infty a_k$ in $\mathbb{C}$ is said to be {\em Ces\`aro summable}, if the averaging limit satisfy
\begin{equation*}
    \lim_{N \to \infty }\dfrac{a_0+\dots+a_N}{N+1} <\infty.
\end{equation*}
It is trivial that every summable series is Ces\`aro summable. But note that although some series are divergent in the classical sense, they can be Ces\`aro summable, for instance, the alternating series $\sum_{k=0}^\infty (-1)^k$ is Ces\`aro summable but not summable. This better convergence property of the Ces\`aro means naturally leads to the definition of the Ces\`aro operator acting on analytic functions. 
For an analytic function $f$ defined in $\mathbb{D}$,  with the series expansion \eqref{ftaylor},
the corresponding {\em Ces\`aro operator} $\mathscr{C}f$ is an analytic function defined by 
\begin{equation*}
    \mathscr{C}f(z):=\int_0^1 \dfrac{f(tz)}{1-tz} dt =  \sum_{k=1}^\infty \bigg(\dfrac{1}{k+1} \sum_{n=1}^k a_n \bigg)z^k, \quad z \in \mathbb{D.}
\end{equation*} 
We refer the reader to  \cite{MA26} for an overview of the theory of the Ces\`aro operator and its applications.

\medskip

\begin{example}\label{EXEF}
    Consider the Koebe function $k$ defined in \eqref{koebe}.
    It can be easily seen that the corresponding the Ces\`aro operator $\mathscr{C}k$ is given by
    \begin{equation*}
        \mathscr{C}k(z)=\dfrac{z}{2(1-z)^2}=\dfrac{1}{2}k(z), \quad z \in \mathbb{D}.   \end{equation*}  In other words, $k$ is an eigenfunction of $\mathscr{C}$ corresponding to the eigenvalue $1/2$.
\end{example}
\medskip
 \noindent  Observe that the univalence of an analytic function $f$ is not preserved under the map $\mathscr{C}f$. For example, consider the function $f(z)=z+z^2/2$ defined on $\mathbb{D}$, which is univalent in $\mathbb{D}$. The corresponding $\mathscr{C}f$ is given by $\mathscr{C}f(z)=(z+z^2)/2$, for all $z \in \mathbb{D}$. We can see that $\mathscr{C}f'(1/2)=0$, which implies $\mathscr{C}f$ is not univalent throughout $\mathbb{D}$. Robertson's study \cite{RO36} on the univalence of the Ces\`aro operator is an early and directly relevant work, which establishes certain conditions under which the Ces\`aro sum inherits the univalence. A recent works regarding the geometric properties of the Ces\`aro operator can be seen in \cite{SA17, HU25}.
        As in the case of the Bernardi operator, we are interested in studying the univalence behavior of the Ces\`aro operator in its harmonic analog, similar to that in Definition \ref{D1BER}. For that, we use the existing definition \cite{HU25} of the harmonic Ces\`aro operator, which is given below.
        \begin{definition}\label{DEFCES}
            Let $f=h+\overline{g}$ be a harmonic function in $\mathbb{D}$ with the series representation \eqref{fharmonic} in $\mathbb{D}$. Then the harmonic Ces\`aro operator is defined by 
            \begin{align*}
                \mathscr{C}f(z)&:= \int_0^1  \dfrac{h(tz)}{1-tz} dt +\overline{\int_0^1 \dfrac{g(tz)}{1-tz}dt}\\
                &~=\sum_{k=1}^\infty \dfrac{1}{k+1} \sum_{n=1}^k a_n z^k+\overline{\sum_{k=1}^\infty \dfrac{1}{k+1} \sum_{n=1}^k b_n z^k}, \quad z \in \mathbb{D}.
            \end{align*}
        \end{definition}
From Example \ref{EXEF}, we have seen that the Ces\`aro operator shrinks the Koebe function.  This motivates us to study the univalent functions satisfying $\mathscr{C}f=\sigma f$. In fact, we obtain the following characterization for such functions, which is similar to Proposition \ref{P1BER}.
   \begin{proposition}\label{P1CES}
      Let $f\neq0$ be a harmonic function defined in $\mathbb{D}$ of the form \eqref{fharmonic} such that $\mathscr{C}f=\sigma f$ for some $\sigma \neq 0 \in \mathbb{C}$. Then $f$ is univalent in $\mathbb{D}$ if and only if $f$ is of the form $f(z)=ak(z)+\overline{bk(z)}$ for all $z \in \mathbb{D}$ with $|a|\neq |b|$, where $k$ is the Koebe function given in \eqref{koebe} and $\sigma=1/2$.
   \end{proposition}
     \begin{proof}
         Observe that $\mathscr{C}f=\sigma f$ implies
         \begin{equation*}
             \sum_{k=1}^\infty\dfrac{1}{k+1} \sum_{n=1}^k a_n z^k+\overline{\sum_{k=1}^\infty \dfrac{1}{k+1} \sum_{n=1}^k b_n z^k}=\sigma\bigg(\sum_{k=1}^\infty a_k z^k +\overline{\sum_{k=1}^\infty b_k z^k}\bigg).
         \end{equation*}
         Then for all $k\geq 1$, we have
         \begin{equation}\label{E1CESARO}
             \dfrac{1}{k+1}\sum_{n=1}^k a_n=\sigma a_k, ~ \text{and} ~   \dfrac{1}{k+1}\sum_{n=1}^k b_n=\sigma b_k.
         \end{equation}
         Assume $f$ is univalent in $\mathbb{D}$.
         Since $J_f(0)=|a_1|^2-|b_1|^2\neq 0$, we get  $a_1\neq b_1$. In particular, we can say that both $a_1$ and $b_1$ cannot be simultaneously zero. Without loss of generality, assume $a_1\neq 0$. Then we have $a_1/2=\sigma a_1$, which implies $\sigma=1/2$. Substituting this value in \eqref{E1CESARO} to obtain 
         \begin{equation*}
             2\sum_{n=1}^k a_n=(k+1) a_k, ~\text{and} ~ 2\sum_{n=1}^k b_n=(k+1) b_k. 
         \end{equation*}
         Consequently, we get the recurrence relation
         \begin{equation*}
             2a_k=2\bigg(\sum_{k=1}^{k} a_n -\sum_{n=1}^{k-1}a_n\bigg)=(k+1)a_k-ka_{k-1}, \quad k=2,3,\dots.
         \end{equation*}
         In other words, we have $(k-1)a_k=ka_{k-1}$, which implies $a_k=k/(k-1) a_{k-1}$. Induction yields $a_k=ka_1$. Similarly, $b_k=kb_1$. Consequently, for each $z\in \mathbb{D}$, we can write $f$ is of the form 
         \begin{equation}\label{EIGFNCES}
             f(z)=a\dfrac{z}{(1-z)^2}+\overline{b\dfrac{z}{(1-z)^2}}, \quad  |a|\neq|b|.
         \end{equation}
        Conversely, if we assume $f$ is of the form \eqref{EIGFNCES}, we can write $f=g\circ k$, where $k$ is the Koebe function and  $g(z)=az+\overline{bz}$ with $|a|\neq|b|$. Since $g$ is sense-preserving and affine, we get $g$ is univalent and therefore, $f$ is univalent. Moreover, in this case $\mathscr{C}f=f/2$. This completes the proof.
     \end{proof}
       \subsection{The Volterra operator}
          Next we have another classical integral operator, namely, the {\em Volterra operator} $\mathscr{V}$  defined by 
     \begin{equation*}
         \mathscr{V}f(z):=\int_0^z f(t) dt, \quad z \in \mathbb{D},
     \end{equation*}
     where $f$ is an analytic function defined in $\mathbb{D}$. Motivated by this, Pommerenke \cite{PO77} introduced a more flexible integral transform $\mathscr{V}_\phi $ which is defined as
     \begin{equation*}
          \mathscr{V}_\phi f(z):= \int_0^z f(t) \phi'(t) dt, \quad z \in \mathbb{D},
     \end{equation*}
     where $f$ and $\phi$ are two analytic functions defined in $\mathbb{D}$. 
  It can be easily seen that if $\phi(z)=z$, then $\mathscr{V}_\phi$ reduces to the classical Volterra operator. See \cite{AL95} and the survey article \cite{SI06} for fundamentals on this operator. A recent work \cite{KA25} also gives a detailed study on the univalence and convexity of the Volterra-type operator. In relation to the Landau theorem, because functions satisfying $f(0)=0$ and $f'(0)\neq 0$ are more convenient to work with, in this case, we may assume that the analytic functions $f$ and $\phi$ admit the series expansions 
     \begin{equation}\label{ftaylorvolt}
         f(z):=a_0+\sum_{k=1}^\infty a_k z^k, ~ \text{and} ~ \phi(z):=z+\sum_{k=2}^\infty c_k z^k, \quad z\in \mathbb{D}.
     \end{equation}
  In this case, for each $z \in \mathbb{D}$, we can verify that
  \begin{align*}
      f(z) \phi'(z)&=\bigg(a_0+\sum_{k=1}^\infty a_k z^k\bigg)\bigg(1+\sum_{k=2}^\infty kc_k z^{k-1}\bigg)\\
      &=a_0+a_0\sum_{k=1}^\infty (k+1) c_{k+1} z^k+\sum_{k=1}^\infty a_k z^k+\sum_{n=1
      }^\infty \sum_{m=2}^\infty a_n mc_m z^{n+m-1}.
  \end{align*} 
  By taking $k=n+m-1$ in the last series expansion, we get
  \begin{align}\label{EQ01VOLT}
      f(z) \phi'(z)=a_0+a_0\sum_{k=1}^\infty (k+1) c_{k+1} z^k+\sum_{k=1}^\infty a_k z^k+\sum_{k=2}^\infty \bigg(\sum_{n=1}^{k-1} (k-n+1) a_n c_{k-n+1}\bigg)z^k.
  \end{align}
  Now for a fixed $z \in \mathbb{D}$, integrating \eqref{EQ01VOLT} along the straight line from $0$ to $z$, we have
  \begin{align*}
      \mathscr{V}_\phi f(z)&=\int_0^z \bigg(a_0+a_0\sum_{k=1}^\infty (k+1) c_{k+1} t^k+\sum_{k=1}^\infty a_k t^k+\sum_{k=2}^\infty \bigg(\sum_{n=1}^{k-1} (k-n+1) a_n c_{k-n+1}\bigg)t^k\bigg) dt\\
      &=a_0z +   \sum_{k=2}^\infty a_0 c_k z^k+\sum_{k=2}^\infty \dfrac{a_{k-1}}{k}z^k+\sum_{k=3}^\infty \dfrac{1}{k}\bigg(\sum_{n=1}^{k-2}(k-n) a_n c_{k-n}\bigg) z^k\\
      &=a_0z+ \sum_{k=2}^\infty \bigg(a_0c_k+\dfrac{1}{k}\bigg(a_{k-1}+\sum_{n=1}^{k-2}(k-n)a_nc_{k-n}\bigg) \bigg) z^k, \quad z \in \mathbb{D}.
  \end{align*}
Unlike the Bernardi and the Ces\`aro operators, there is no possibility of characterizing the univalent functions that satisfy $\mathscr{V}_\phi f =\sigma f$. In fact, the following remark shows that there is no non-zero $\sigma$ satisfying $\mathscr{V}_\phi f =\sigma f$.
\begin{remark}
   Assume there exists a constant $\sigma \in \mathbb{C}$ and a non-zero function $f$ such that $\mathscr{V}_\phi f =\sigma f$, which implies $0=\mathscr{V}_\phi f(0)=\sigma f(0)$. Hence, if $\sigma \neq 0$, then $f(0)=0$. Now, differentiating, we get 
    \begin{equation*}
       ( \mathscr{V}_\phi f)'(z)=f(z) \phi'(z)=\sigma f'(z) \implies \sigma  f'(z)-\phi'(z) f(z)=0,
    \end{equation*}
    which is a linear differential equation. On solving, we get $f(z)=C e^{\phi'(z)/\sigma}$, for all $z \in \mathbb{D}$. Since $f(0)=0$, we have $C=0$, which implies $f \equiv 0$.
    Next, if $\sigma=0$, then $\mathscr{V}_\phi f(z)=0$, for all $z \in \mathbb{D}$, which further differentiates gives $f(z) \phi'(z)=0$ for all $z \in \mathbb{D}$. Since $\phi$ is a non-constant function, we get an open set $\Omega$ such that $\phi'(z) \neq 0$ for all $z \in \Omega$. In other words, $f(z)=0$ for all $z \in \Omega$. By the identity theorem, we get $f \equiv 0$. 
\end{remark}
  
 Now we observe that even the univalence of both the functions $f$ and $\phi$ is not sufficient for $\mathscr{V}_\phi f$ to be univalent. For example, if we take $f(z)=z=\phi(z)$ in $\mathbb{D}$, the corresponding $\mathscr{V}_\phi f(z)=z^2/2$, which is clearly not univalent in $\mathbb{D}$.  Hence, it is natural to study under what radius the function $\mathscr{V}_\phi f$ is going to be univalent.
  It motivates us to study the Landau-type theorems for the Volterra operators in association with harmonic functions.
     We define the harmonic version of the Volterra operator in the following way.
     \begin{definition}
         Let $f=h+\overline{g}$ be a harmonic function in $\mathbb{D}$ with the representation 
         \begin{equation}\label{fharmonicvolt}
             f(z):=a_0+\sum_{k=1}^\infty a_k z^k+\overline{b_0+\sum_{k=1}^\infty c_kz^k}, \quad z \in \mathbb{D},
         \end{equation}
         and $\phi$ be an analytic function in $\mathbb{D}$ with the series form given in \eqref{ftaylorvolt}. Then the harmonic Volterra-type integral operator is defined as
         \begin{align*}
             \mathscr{V}_\phi f(z)&:= \int_0^z h(t) \phi'(t) dt+\overline{\int_0^z g(t) \phi'(t) dt}\\
             &~=a_0z+\overline{b_0z}+\sum_{k=2}^\infty \bigg(a_0c_k+\dfrac{1}{k}\bigg(a_{k-1}+\sum_{n=1}^{k-2}(k-n)a_nc_{k-n}\bigg) \bigg) z^k\\
             & \qquad \qquad \qquad+\overline{\sum_{k=2}^\infty \bigg(b_0c_k+\dfrac{1}{k}\bigg(b_{k-1}+\sum_{n=1}^{k-2}(k-n)b_nc_{k-n}\bigg) \bigg) z^k},\quad z \in \mathbb{D}.
         \end{align*}
     \end{definition}
     \subsection{The Hornich  operator}
In the previous cases, all the operators under consideration were only linear integral operators acting on certain classes of harmonic functions. It is natural to ask whether linearity plays any specific role in the univalence, i.e., whether analogous results persist for nonlinear operators. 
In particular, we will explore the univalence of the Hornich scalar multiplication operator \cite{HO69}, a nonlinear integral operator that has attracted considerable interest in geometric function theory due to its rich algebraic and geometric properties. For $\gamma \in \mathbb{C}$, the Hornich operator $\mathscr{H}_\gamma$ is defined as
\begin{equation*}
    \mathscr{H}_\gamma f (z):=\int_0^z f'(t) ^\gamma dt, \quad z \in \mathbb{D},
\end{equation*}
where $f$ is a locally univalent analytic function in $\mathbb{D}$. There is no explicit series representation for $\mathscr{H}_\gamma f$ available in the literature; however, we provide it under the restriction of $\gamma$ to $\mathbb{N}$, in the proof of Theorem \ref{T1HOR}.  Observe that if we take $\mathcal{H}$ as the class of locally univalent analytic functions on $\mathbb{D}$ with $f(0)=f'(0)-1=0$, then for $\gamma \in\mathbb{C}$ and $f,g \in \mathcal{H}$, the operations given by
\begin{equation*}
    \gamma \odot f=\int_0^z f'(t)^\gamma dt, ~ \text{and} ~ f \oplus g:= \int_0^z f'(t) g'(t) dt,
\end{equation*}
makes $\mathcal{H}$ a vector space in $\mathbb{C}$, which is called a {\em Hornich space}. Certain mapping properties, including necessary condition for the univalence of the Hornich operator composed with the Alexander transform, have been studied well in \cite{KI04}. 
 As in the previous cases, our main interest is the harmonic analog of the  Hornich scalar multiplication operator,  which is defined as follows.
 \begin{definition}\label{DEFHORN}
      Let $f=h+\overline{g}$ be a harmonic function defined on $\mathbb{D}$ with the series representation \eqref{fharmonic} in $\mathbb{D}$ with $a_1, b_1 \neq 0$. For $\gamma \in \mathbb{C}$, we denote $\mathscr{H}_\gamma$ for the operator defined by
    \begin{align}\label{HOR}
   \nonumber     \mathscr{H}_\gamma f (z)&:= \int_0^z h'(t) ^\gamma dt+\overline{\int_0^z g'(t)^\gamma dt}, \quad z \in \mathbb{D}.
    \end{align} 
 \end{definition}

\medskip
As in the case of the Bernardi and the Ces\`aro operators, we establish a characterization for univalent functions $f$ that satisfy $\mathscr{V}_\phi f =\sigma f$. See the following result.

\begin{proposition}
    For $\gamma \neq 1 \in \mathbb{N}$, let $f \neq 0$ be a harmonic function defined in $\mathbb{D}$ that satisfy $\mathscr{H}_\gamma f=\sigma f$ for some $\sigma\neq 0 \in \mathbb{C}$. Then f is univalent in $\mathbb{D}$ if and only if $f$ is of the form  $f(z)=az$ or $f(z)=\overline{az}$, for all $z\in \mathbb{D}$ with $|a|=1$ and $\sigma=1$.
\end{proposition}
\begin{proof}
If $f$ is of the form $f(z)=az$ or $f(z)=\overline{bz}$, then  trivially $f$ is univalent in $\mathbb{D}$. If $\mathscr{H}_\gamma f=\sigma f$, by the definition of $\mathscr{H}_\gamma$, we get $\sigma=1$. Conversely, let $f=h+\overline{g}$ be a univalent function that satisfies $\mathscr{H}_\gamma f=\sigma f$. Then we have
    \begin{equation*}
        h(z)+\overline{g(z)}=\sigma\int_0^z h'(t)^\gamma dt+\sigma\overline{\int_0^z g'(t)^\gamma dt},
    \end{equation*}
    which gives
    \begin{equation*}
        h'(z)= \sigma h'(z)^\gamma ~ \text{and}~ g'(z)=\sigma g'(z)^\gamma, \quad z \in \mathbb{D}.
    \end{equation*}
    Since $h'(z)\neq 0$ for some $z \in \mathbb{D}$, then $h'(z)$ belongs to the set
    $$A_\gamma:=\{z\neq 0\in \mathbb{C}:z^{\gamma-1}=1/\sigma\},$$ where for each $\gamma \neq 1$, $A_\gamma$ is a discrete subset of $\mathbb{C}$. That is, the image of $\mathbb{D}$ under the map $h'$ is $A_\gamma$, which is not an open set. Hence,  $h'$ must be a constant function due to the well-known open mapping theorem. Similarly, $g'$ is also constant in $\mathbb{D}$.
    Consequently, we have  $f(z)=az+\overline{bz}+c$, for all $z \in \mathbb{D}$, where $a$, $b$, and $c$ are complex numbers such that $a=\sigma a^\gamma$ and $b=\sigma b^\gamma$. Hence if $\gamma$ is an integer greater than $1$, then $a=\sigma a^\gamma$ implies $a=0$ or $a^{\gamma-1}=1/\sigma$ and similarly for $b$. Since $f$ is univalent in $\mathbb{D}$, we have $J_f(0)=|a|^2-|b|^2\neq 0$. In other words, $a$ and $b$ cannot lie in the same circle. That is,  we get $f$ is of the form $f(z)=az$ or $f(z)=\overline{az}$, where $a^{\gamma-1}=1/\sigma$. However, in this case, $\mathscr{H}_\gamma f=\sigma f$ implies $\sigma=1$. This completes the proof.
\end{proof}
\section{Key Lemmas}

   In this section, we present certain preliminary results that are crucial for our main results. We begin with the following sufficient condition for the univalence of a harmonic function. 
\begin{lemma}{\normalfont\cite[Theorem 5.17]{CL84}}\label{L2.1}
    Let $f=h+\overline{g}$ be a locally univalent harmonic function defined on $\mathbb{D}$, and $h+\alpha g$ is a convex function for some $\alpha$ with $|\alpha|\leq 1$. Then $f$ is univalent and close-to-convex in $\mathbb{D}$.
\end{lemma}
The next result gives a sufficient condition for the Bernardi operator to be convex.
\begin{lemma}{\normalfont \cite[Theorem 1.1]{BR25}}\label{L2.2}
    For $\lambda \in [0,1)$, let $f$ be analytic in $\mathbb{D}$ with $f(0)=0=f'(0)-1$. If $f$ satisfies 
    \begin{equation}\label{INEQ2.1}
         \bigg|\dfrac{zf'(z)}{f(z)}-1\bigg|<M, \quad 0<M<\sqrt{\lambda^2+1}-\lambda, \quad z \in \mathbb{D},
    \end{equation}
    then $\mathscr{B}_\lambda f$ is convex in $\mathbb{D}$.
\end{lemma}

We provide the following result, which gives certain coefficient estimates for a bounded harmonic function.

\begin{lemma}{\normalfont \cite[Lemma 2.1]{LI09}}\label{L2}
     For $M\geq 1$,  let $f$ be a harmonic function with the representation \eqref{fharmonic} in $\mathbb{D}$. If $\lambda_f(0)=1$ and $|f(z)|<M$ for all $z \in \mathbb{D}$, then we have the following:
    \begin{enumerate}[label=\textnormal{(\alph*)}]
    \item $|a_k|, |b_k| \leq \sqrt{M^2-1}$, for $k=2,3,\dots$,\\
        \item $|a_k|+|b_k| \leq \sqrt{2(M^2-1)},$ for $k=2,3,\dots$.
    \end{enumerate}
    For $M=1$, the result is sharp for the function $f(z)=cz$ or $f(z)=\overline{cz}$, for $|c|=1$.
\end{lemma}

Next, we present several identities, which are useful in the proofs of our results.
\begin{lemma}\label{identitieslemma}
   For $0\leq r<1$, we have
    \begin{enumerate}[label=\textnormal{(\alph*)}]
        \item $\sum_{k=2}^\infty kr^{k-1}=\dfrac{1}{(1-r)^2}-1=\dfrac{r(2-r)}{(1-r)^2}$.
        \item $\sum_{k-2}^\infty k^2 r^{k-1}=\dfrac{1+r}{(1-r)^3}-1=\dfrac{r^3-3r^2+4r}{(1-r)^3}$.
        \item $\sum_{k=2}^\infty \dfrac{k}{k+1}r^{k-1}=\dfrac{r}{1-r}+\dfrac{\log(1-r)}{r^2}+\dfrac{1}{r}+\dfrac{1}{2}$.
        \item $\sum_{k=2}^\infty \dfrac{k^2}{k+1} r^{k-1}=\dfrac{r}{(1-r)^2}-\dfrac{\log(1-r)}{r^2}-\dfrac{1}{r}-\dfrac{1}{2}$.
    \end{enumerate}
\end{lemma}
\begin{proof}
    Proof of (a) and (b) follows by differentiating the series representation of the Koebe function, which is given in \eqref{koebe}.
    To obtain (c) and (d), write 
    \begin{equation*}
    \dfrac{k}{k+1}=1-\dfrac{1}{k+1}, ~ \text{and} ~  \dfrac{k^2}{k+1}=k-1+\dfrac{1}{k+1}. 
    \end{equation*}
    Thus, the identity follows from the series expansions
    \begin{equation*}
     \sum_{k=2}^\infty r^{k-1}=\dfrac{r}{1-r}, ~   \sum_{k=1}^\infty kr^k=\dfrac{r}{(1-r)^2}, ~ \text{and} ~\sum_{k=3}^\infty \dfrac{r^k}{k}=-\log(1-r)-r-\dfrac{r^2}{2}.
    \end{equation*}
\end{proof}
Finally, we provide an estimate for the quantity $\log(1-z)+z$, where $z$ varies over the boundary of $\mathbb{D}$.
\begin{lemma}\label{minlog}
    For $|z|=1$, we have
    $$ |\log(1-z)+z|\geq 1-\log 2,$$
    and the minimum is attained at $z=-1$.
\end{lemma}
\begin{proof}
    Observe that
    \begin{equation*}
    z^2\int_0^1 \dfrac{t}{1-tz}dt=    \int_0^z \dfrac{t}{1-t}dt=\int_0^z \dfrac{1}{1-t}dt-\int_0^z  dt=-\log(1-z)-z.
    \end{equation*}
   For $|z|=1$ and $t \in (0,1)$, simple computations give
    \begin{equation*}
        \real \bigg(\dfrac{1}{1-tz} \bigg)=\dfrac{1-t\real z}{|1-tz|^2}=\dfrac{1-t\real z}{1+t^2-2t\real z}\geq \dfrac{1}{1+t},
    \end{equation*}
   which leads to
   \begin{align*}
       |\log(1-z)+z|&=\bigg|\int_0^1 \dfrac{t}{1-tz} dt\bigg|\geq \real \int_0^1 \dfrac{t}{1-tz}dt
       \geq \int_0^1 \dfrac{t}{1+t} dt
       =1-\log 2.
   \end{align*}
   This completes the proof.
\end{proof}
\section{Main Results}
This section is devoted to statements of the main results we discuss regarding the univalence of several operators. We also discuss several consequences and connect our results to existing work. In particular, for the Landau-type theorems associated with each operator, we develop a unified coefficient hypothesis that encompasses a wide range of well-known coefficient bounds for several subclasses of harmonic functions. Along with the statements of the results, certain geometrical behavior of sharp functions is illustrated. Furthermore, numerical estimates of the Landau radii are tabulated for reference. Now we begin with our main results associated with the  Bernardi operator.

\subsection{The Bernardi Operator}

   In \cite[Theorem 1]{JA03}, a univalent close-to-convex harmonic function is constructed using the Alexander transform of a starlike function.
  Since the Bernardi operator is a one-parameter family of integral operators that is an extension of the Alexander operator, it is natural to ask the question whether the theorem in \cite{JA03} persists throughout the larger family. In fact, our first main result answers the question affirmatively. That is, in the following result, we construct a univalent close-to-convex harmonic function associated with the Bernardi transform of an analytic function with suitable hypotheses.
\begin{theorem}\label{T1BER}
    For $\lambda \in [0,1)$, let $\mu \in \mathbb{C}$ such that 
    \begin{equation*}
        0<|\mu|<\dfrac{\lambda+1}{2(2\lambda+1)},
    \end{equation*}
    and $f$ be an analytic function defined on $\mathbb{D}$ with $f(0)=0=f'(0)-1$. If $f$ satisfies \eqref{INEQ2.1}, then the function $F_\lambda$ defined by 
    \begin{equation}\label{EQ2.1}
        F_\lambda(z):=\mathscr{B}_\lambda f(z)+\overline{\mu f(z)}, \quad z \in \mathbb{D}
    \end{equation}
    is  univalent and close-to-convex in $\mathbb{D}$.
\end{theorem}

\begin{remark}
    Recall that when $\lambda=0$, the operator $\mathscr{B}_\lambda$ coincides with $\mathscr{A}$ and in this case \eqref{INEQ2.1} reduces to $|(zf'/f)-1|<1$. Hence, Theorem \ref{T1BER} coincides with \cite[Theorem 1]{JA03}.
   \end{remark}
 It is worth noting that  Theorem \ref{T1BER} establishes the univalence of $F_\lambda$ under the hypotheses \eqref{INEQ2.1} on the function $f$.
So it is natural to ask whether, if we replace \eqref{INEQ2.1} on $f$ with certain weaker conditions, can we determine the radius of the largest disk in which $F_\lambda$ defined in \eqref{EQ2.1} is univalent? In fact, by considering a generalized coefficient condition, we try to establish a sharp version of the Landau theorem for the function $F_\lambda$  as follows.
\begin{theorem}\label{T2BER}
     For $\lambda>-1$ and $\mu \in \mathbb{C}$ with $|\mu|\neq 1$, let $f$ be an analytic function in $\mathbb{D}$ with the representation \eqref{ftaylor} and $f'(0)=1$. If $|a_k|\leq \Psi(k)$ for each $k=2,3,\dots$, where $\Psi$ satisfies
     \begin{equation}\label{conditionpsi}
        \liminf_{k \to \infty} \Psi(k)>0, ~ \text{and} ~ \limsup_{k \to \infty} \Psi(k)^{1/k}=1.
     \end{equation}
     Then the function $F_\lambda$ given in \eqref{EQ2.1} is univalent in the disk $\mathbb{D}_{r_0}$ and $F_\lambda(\mathbb{D}_{r_0})$ contains the disk $\mathbb{D}_{R_0}$, where $r_0$ is the root in $(0,1)$ of the equation
     \begin{equation}\label{A0}
      A_0(r):=   |1-|\mu|| -\sum_{k=2}^\infty \bigg(\dfrac{\lambda+1}{\lambda+k}+|\mu|\bigg)k\Psi(k) r^{k-1}=0,
     \end{equation}
     and 
     \begin{equation}\label{R0}
         R_0:=|1-|\mu||r_0-\sum_{k=2}^\infty \bigg(\dfrac{\lambda+1}{\lambda+k}+|\mu| \bigg)\Psi(k) r_0^k.
     \end{equation}
     For $\mu=0$, the result is sharp for the function $f_\Psi$ given by
     \begin{equation}\label{fpsi}
        f_{\Psi}(z):= z-\sum_{k=2}^\infty \Psi(k) z^k, \quad z \in \mathbb{D}.
    \end{equation}
\end{theorem}

It is interesting to observe that Theorem \ref{T2BER}
 yields several important special cases by choosing well-known bounds for the coefficients. In fact, by choosing the coefficient bound for the class $\mathcal{S}$, which obviously satisfies \eqref{conditionpsi}, we get the following result immediately by taking $\Psi(k)=k$ in Theorem \ref{T2BER}.  
     \begin{corollary}\label{C01BER}  For $\lambda>-1$ and $\mu \in \mathbb{C}$ with $|\mu|\neq 1$, let $f$ be an analytic function in $\mathbb{D}$ with the representation \eqref{ftaylor} and $f'(0)=1$.   If $|a_k|\leq k$ for each $k=2,3,\dots$, then the function $F_\lambda$ given in \eqref{EQ2.1} is univalent in the disk $\mathbb{D}_{r_1}$ and $F_\lambda(\mathbb{D}_{r_1})$ contains the disk $\mathbb{D}_{R_1}$, where $r_1$ is the root in $(0,1)$ of the equation
    \begin{equation*}
       A_1(r):=|1-|\mu|| -\sum_{k=2}^\infty \bigg(\dfrac{\lambda+1}{\lambda+k}+|\mu|\bigg) k^2r^{k-1}=0,  ~\text{and} ~  R_1:=|1-|\mu||r_1-\sum_{k=2}^\infty \bigg(\dfrac{\lambda+1}{\lambda+k}+|\mu|\bigg)kr_1^k.
    \end{equation*}
    For $\mu=0$, the sharpness is obtained for the function $f_s$ given by
    \begin{equation}\label{fsharpces}
     f_s(z):= 2z-\dfrac{z}{(1-z)^2}=z-\sum_{k=2}^\infty kz^k, \quad z \in \mathbb{D}.
 \end{equation}
 \end{corollary}

 \begin{table}[H]
\centering
\small
\resizebox{0.99\textwidth}{!}{\begin{tabular}{|c| c| c| c| c| c| c| c| c|c| c|c|c|c|c|}
\hline
 $\mu$ &0 & 0 & 0 & 0 & 0  & 0 & 0.5 &0.5 & 0.5 & 0.5 & 0.5 & 0.5  \\
\hline

$\lambda$ &  -0.5 & 0 &0.5 & 1 & 1.5 & 2 & -0.5 & 0 & 0.5 & 1 & 1.5 & 2\\
\hline 
 $r_1$ & 0.3808 & 0.2928 & 0.2561 & 0.2359 & 0.2231 & 0.2142 & 0.1177 & 0.1018 & 0.0939 & 0.0892 & 0.0861 & 0.0839 \\
 \hline
 $R_1$ & 0.2318 & 0.1715 & 0.1480 & 0.1354 & 0.1276 & 0.1222 & 0.0317 & 0.0271 & 0.0249 & 0.0236 & 0.0221 & 0.0156\\
 \hline
\end{tabular}}

\resizebox{0.99\textwidth}{!}{\begin{tabular}{|c| c| c| c| c| c| c| c| c|c| c|c|c|c|c|}
\hline
 $\mu$ &1.5 & 1.5 & 1.5 & 1.5 & 1.5  & 1.5 & 2 &2 & 2 & 2 & 2 & 2  \\
\hline

$\lambda$ &  -0.5 & 0 &0.5 & 1 & 1.5 & 2 & -0.5 & 0 & 0.5 & 1 & 1.5 & 2\\
\hline 
 $r_1$ & 0.0598 & 0.0554 & 0.0531 & 0.0516 & 0.0506 & 0.0498 & 0.0878 & 0.0831 & 0.0804 & 0.0786 & 0.0774 & 0.0765 \\
 \hline
 $R_1$ & 0.0156 & 0.0144 & 0.0137 & 0.0133 & 0.0131 & 0.0129 & 0.0467 & 0.0440 & 0.0425 & 0.0416 & 0.0409 & 0.0404\\
 \hline
\end{tabular}}
\caption{The values of $r_1$ and $R_1$ for different values of $\mu$ and $\lambda$}
\end{table}
By taking $\lambda=0$ in Corollary \ref{C01BER} and using the identities from Lemma \ref{identitieslemma}, we have the following result, which in particular gives a Landau-type theorem for the Alexander transform of analytic functions.

\begin{corollary}\label{C02BER} For $\mu \in \mathbb{C}$ with $|\mu|\neq 1$, let $f$ be an analytic function in $\mathbb{D}$ with the representation \eqref{ftaylor} and $f'(0)=1$. If $|a_k|\leq k$, for $k=2,3,\dots,$ then the function $F_0$ given by $ F_0(z):=\mathscr{A}f(z)+\overline{\mu f(z)}$
     is univalent in the disk $\mathbb{D}_{r_2}$ and $F_0(\mathbb{D}_{r_2})$ contains the disk $\mathbb{D}_{R_2}$ where $r_2$ is the root in $(0,1)$ of the equation
    \begin{equation*}
        A_2(r):=|1-|\mu||-\dfrac{r(2-r)}{(1-r)^2}-|\mu|\bigg(\dfrac{r^3-3r^2+4r}{(1-r)^3}\bigg)=0,
    \end{equation*}
    and
    \begin{equation*}
        R_2:=|1-|\mu||r_2-\dfrac{r_2^2}{1-r_2}-|\mu|\dfrac{r_2^2(2-r_2)}{(1-r_2)^2}.
    \end{equation*}
    In particular, $\mathscr{A}f$ is univalent in the disk $\mathbb{D}_{1-1/\sqrt{2}}$ and $(\mathscr{A}f)(\mathbb{D}_{1-1/\sqrt{2}})$ contains the disk $\mathbb{D}_{3-2\sqrt{2}}$. In this case, the result is sharp for the function $f_s$ given in \eqref{fsharpces}.
    \end{corollary}
 \begin{remark}
         Let $\Omega$ be a domain bounded by $\mathbb{D}_{1-1/\sqrt{2}}$ and $\mathcal{S}(\Omega)$ be the class of all analytic functions $f$ of the form \eqref{ftaylor} defined in $\mathbb{D}$ with $a_1=1$, which is univalent in $\Omega$. Then from Corollary \ref{C02BER}, we can see that the Alexander transform of every function in $\mathcal{S}(\Omega)$ is contained in $\mathcal{S}(\Omega)$. In other words, the class $\mathcal{S}(\Omega)$ is invariant under the operator $\mathscr{A}$. Moreover, one can also conclude that the radius of univalence of the Alexander transform of univalent functions is at least $1-1/\sqrt{2}$. Figure \ref{fig:fourimages2} visualizes how the function $f_s$ and its Alexander transform behaves in $\mathbb{D}$ and $\mathbb{D}_{1-1/\sqrt{2}}$,  where $f_s$ is the map given in \eqref{fsharpces}.
    \end{remark}
        \begin{figure}[H]
    \centering

    \begin{subfigure}[b]{0.35\textwidth}
        \centering
        \includegraphics[width=\textwidth]{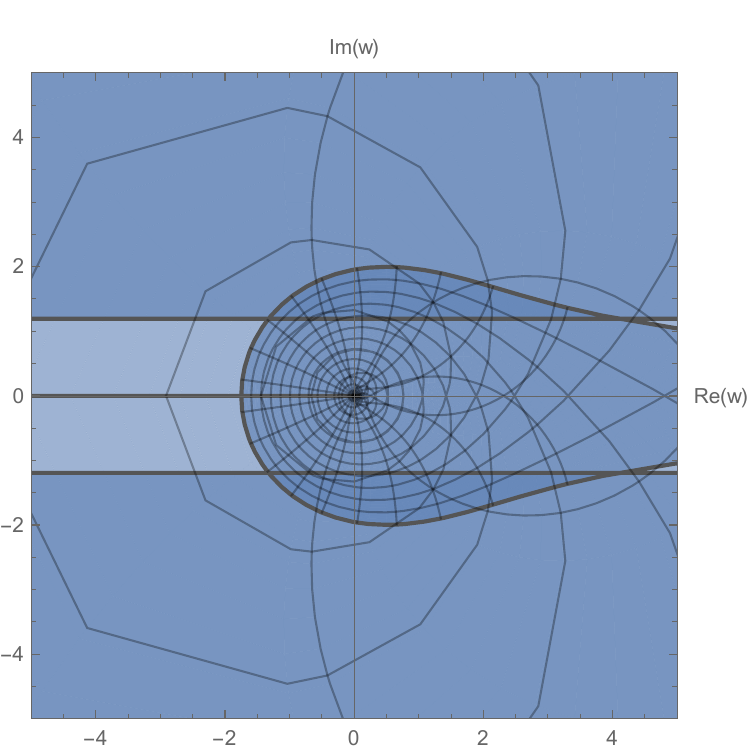}
        \caption{Image of $\mathbb{D}$ under $f_s$}
        \label{fig:f1}
    \end{subfigure}
  \vspace{0.5cm}
    \hfill
    \begin{subfigure}[b]{0.35\textwidth}
        \centering
        \includegraphics[width=\textwidth]{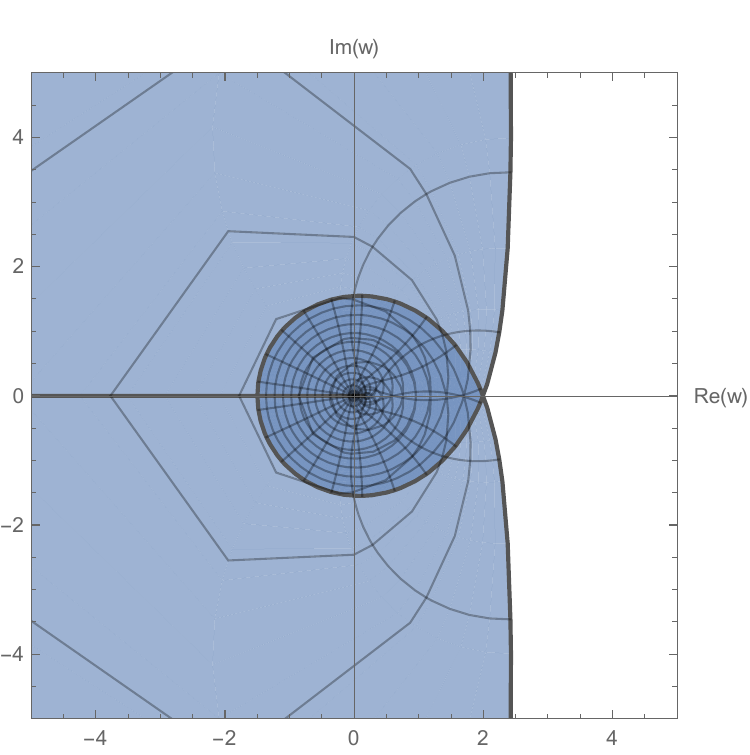}
        \caption{Image of $\mathbb{D}$ under $\mathscr{A}f_s$}
        \label{fig:F1}
    \end{subfigure}

    \vspace{0.5cm}

    \begin{subfigure}[b]{0.35\textwidth}
        \centering
        \includegraphics[width=\textwidth]{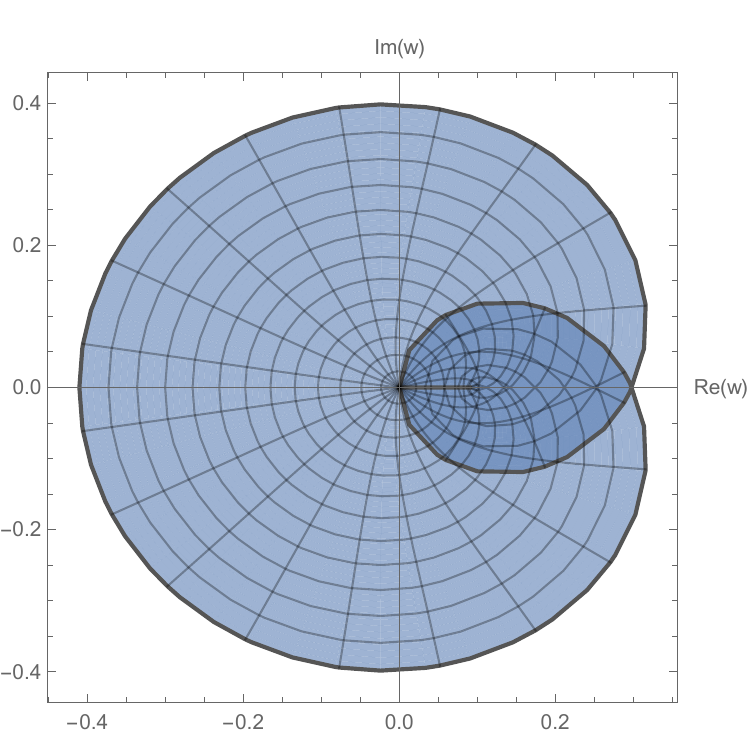}
        \caption{Image of $\mathbb{D}_{1-1/\sqrt{2}}$ under $f_s$}
        \label{fig:f2}
    \end{subfigure}
    \hfill
    \begin{subfigure}[b]{0.35\textwidth}
        \centering
        \includegraphics[width=\textwidth]{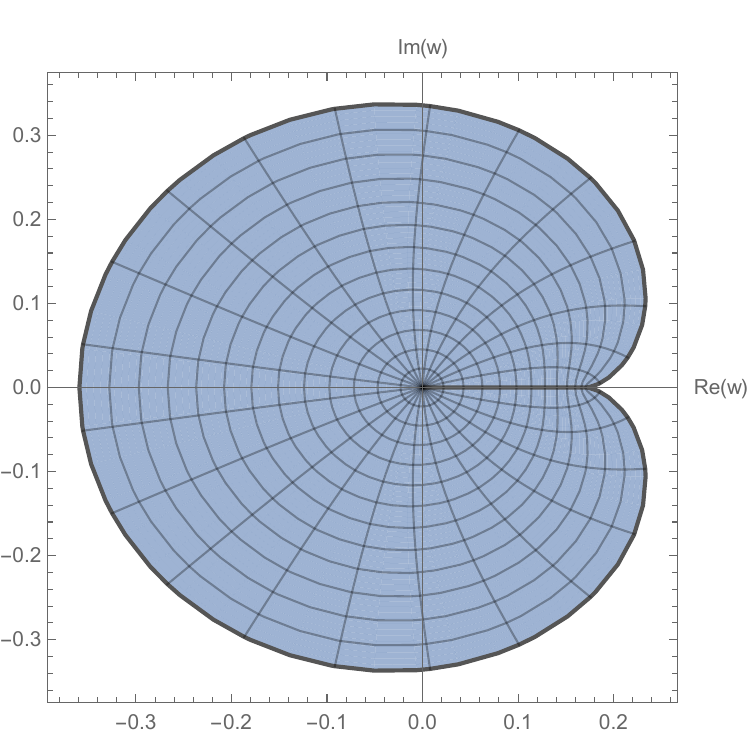}
        \caption{Image of $\mathbb{D}_{1-1/\sqrt{2}}$ under $\mathscr{A}f_s$}
        \label{fig:F2}
    \end{subfigure}

    \caption{Images of $\mathbb{D}$ under $f_s$ and $\mathscr{A}f_s$ and its restriction to the univalent disk $\mathbb{D}_{1-1\sqrt{2}}$}
    \label{fig:fourimages2}
\end{figure}
      By taking $\lambda=1$ in Corollary \ref{C01BER}, the following Landau-type theorem for the Libera operator is obtained.
  \begin{corollary}\label{C03BER} For $\mu \in \mathbb{C}$ with $|\mu|\neq 1$, let $f$ be an analytic function in $\mathbb{D}$ with the representation \eqref{ftaylor} and $f'(0)=1$.    If $|a_k|\leq k$, for $k=2,3,\dots,$ then the function $F_1$ given by $ F_1(z):=\mathscr{L}f(z)+\overline{\mu f(z)}$
     is univalent in the disk $\mathbb{D}_{r_3}$ and $F_1(\mathbb{D}_{r_3})$ contains the disk $\mathbb{D}_{R_3}$ where $r_3$ is the root in $(0,1)$ of the equation
    \begin{equation*}
        A_3(r):=|1-|\mu|| -\dfrac{2r}{(1-r)^2}+\dfrac{2\log(1-r)}{r^2}+\dfrac{2}{r}+1-\dfrac{|\mu|(r^3-3r^2+4r)}{(1-r)^3}=0, 
    \end{equation*}
    and
    \begin{equation*}
        R_3:=|1-|\mu|| r_3 -\dfrac{2r_3^2}{1-r_3}-\dfrac{2\log(1-r_3)}{r_3}-2-r_3-\dfrac{|\mu|r_3^2(2-r_3)}{(1-r_3)^2}.
    \end{equation*}
   In particular, $\mathscr{L}f$
     is univalent in the disk $\mathbb{D}_{r_4}$ and $\mathscr{L}f(\mathbb{D}_{r_4})$ contains the disk $\mathbb{D}_{R_4}$ where $r_4$ is the root in $(0,1)$ of the equation
    \begin{equation*}
        A_4(r):=2-\dfrac{2r}{(1-r)^2}+\dfrac{2\log(1-r)}{r^2}+\dfrac{2}{r}=0, ~\text{and}~ R_4:=  -2-\dfrac{2r_4^2}{1-r_4}-\dfrac{2\log(1-r_4)}{r_4}.
    \end{equation*}
    In this case, the result is sharp for the function $f_s$ given in \eqref{fsharpces}.
    \end{corollary}

     It is worth noting that  if $f$ satisfies $|f(z)|\leq M$ for all $z \in \mathbb{D}$, then by taking $t=uz$, for all $z \in \mathbb{D},$ we can see that
\begin{align*}
    |\mathscr{B}_\lambda f(z)|
    =(\lambda+1)\bigg|\int_0^1 u^{\lambda-1} f(uz) du\bigg|
    \leq(\lambda+1) M \int_0^1 u^{\lambda-1} du=M.  
\end{align*}
That is, boundedness of $f$ implies boundedness of $\mathscr{B}_\lambda f$, which implies
\begin{equation*}
    |F_\lambda(z)|\leq |\mathscr{B}_\lambda f(z)|+|\mu||f(z)|\leq M(1+|\mu|), \quad z\in \mathbb{D}.
\end{equation*}Note that since there are numerous Landau-type results for bounded harmonic functions $f$ in which the Landau radius depends on the bound of $f$, these results can be applied directly to the function $F_\lambda$, yielding only a univalence radius that is independent of the parameter $\lambda$. In this case, by using Lemma \ref{L2}, we can take $\Psi(k)=\sqrt{M^2-1}$ in Theorem \ref{T2BER} to establish a Landau-type theorem for the function $F_\lambda$ associated with a bounded analytic function, where the radii are expressed in terms of $\lambda$, $M$, and $\mu$. The result is as follows.
    \begin{corollary}\label{C04BER}
        For $\lambda>-1$, $M> 1$, and $\mu \in \mathbb{C}$, let $f$ be an analytic function in $\mathbb{D}$ with the representation \eqref{ftaylor} and $f'(0)=1$. If $|f(z)|\leq M$ for all $z \in \mathbb{D}$, then the function $F_\lambda$ given in \eqref{EQ2.1} is univalent in the disk $\mathbb{D}_{r_5}$ and $F_\lambda(\mathbb{D}_{r_5})$ contains the disk $\mathbb{D}_{R_5}$, where 
        \begin{equation*}
            A_5(r):= |1-|\mu||-\sqrt{M^2-1}\sum_{k=2}^\infty \bigg(\dfrac{\lambda+1}{\lambda+k}+|\mu|\bigg)kr^{k-1}=0,
        \end{equation*}
and
\begin{equation*}
    R_5=|1-|\mu||r_5-\sqrt{M^2-1}\sum_{k=2}^\infty \bigg(\dfrac{\lambda+1}{\lambda+k}+|\mu|\bigg)r_5^k.
\end{equation*}
If $M=1$, then $F_\lambda$ is univalent in $\mathbb{D}$ and further if $\mu=0$, then $\mathscr{B}_\lambda f(\mathbb{D})$ contains the disk $\mathbb{D}$. That is, in this case, the result is sharp for the function $f(z)=cz$ or $f(z)=\overline{cz}$ where $|c|=1$.
    \end{corollary}
     \begin{table}[H]
\centering
\small
\resizebox{0.99\textwidth}{!}{\begin{tabular}{|c| c| c| c| c| c| c| c| c|c| c|c|c|}
\hline
 $\mu$& 0& 0& 0& 0& 0& 0& 0.5 & 0.5 &0.5 &0.5 &0.5 &0.5  \\
\hline

$\lambda$ &  -0.5 & 0 & 0.5 & 1& 1.5 &2 & -0.5 & 0 & 0.5 & 1& 1.5 &2\\
\hline 
$M$ & 1.1 & 1.1 & 1.1 & 1.5 & 1.5 & 1.5 & 2 & 2 &2 & 1.1 & 1.1 & 1.1 \\
\hline
 $r_5$ & 0.7903 & 0.6857 & 0.6290 & 0.3867 & 0.3668 & 0.3529 & 0.1423 & 0.1224 & 0.1126 & 0.2953 & 0.2867 & 0.2804 \\
 \hline
 $R_5$ & 0.5751 & 0.4695 & 0.4204 & 0.2280 & 0.2153 & 0.2065 & 0.0379 & 0.0322 & 0.0295 & 0.0849 & 0.0821 & 0.0802\\
 \hline
\end{tabular}}

\resizebox{0.99\textwidth}{!}{\begin{tabular}{|c| c| c| c| c| c| c| c| c|c| c|c|c|}
\hline
 $\mu$& 1.5& 1.5& 1.5& 1.5& 1.5& 1.5& 2&2 & 2& 2& 2& 2 \\
\hline

$\lambda$ &  -0.5 & 0 & 0.5 & 1& 1.5 &2 & -0.5 & 0 & 0.5 & 1& 1.5 &2\\
\hline 
$M$ &  1.5 & 1.5 & 1.5 & 2 & 2 &2& 2.5 & 2.5 & 2.5 & 3 & 3 & 3\\
\hline
 $r_5$ & 0.1044 & 0.0970 & 0.0929 & 0.0610 & 0.0597 & 0.0589 & 0.0826 & 0.0778 & 0.0751 & 0.0606 & 0.0596 & 0.0589  \\
 \hline
 $R_5$ & 0.0274 & 0.0253 & 0.0242 & 0.0157 & 0.0153 & 0.0151 & 0.0430 & 0.0404 & 0.0389 & 0.0312 & 0.0307 & 0.0303\\
 \hline
\end{tabular}}
\caption{The values of $r_5$ and $R_5$ for different values of $\mu$, $M$, and $\lambda$}
\end{table}
    By taking $\lambda=0$ in Corollary \ref{C04BER}, we get the Landau theorem for the Alexander transform of bounded functions.
   \begin{corollary}\label{CO5BER}
       For $M> 1$ and $\mu \in \mathbb{C}$ with $|\mu|\neq 1$, let $f$ be an analytic function in $\mathbb{D}$ with the representation \eqref{ftaylor} and $f'(0)=1$. If $|f(z)|\leq M$ for all $z\in \mathbb{D}$, then the function $F_0=\mathscr{A}f+\overline{\mu f}$ is univalent in the disk $\mathbb{D}_{r_6}$ and $F_0(\mathbb{D}_{r_6})$ contains the disk $\mathbb{D}_{R_6}$, where $r_6$ is the root in $(0,1)$ of the equation
       \begin{equation*}
           A_6(r):=|1-|\mu||(1-r)^2-\sqrt{M^2-1}(r(1-r)+|\mu|r(2-r))=0,
       \end{equation*}
       and 
       \begin{equation*}
           R_6:=|1-|\mu||r_6+\sqrt{M^2-1}(\log(1-r_6)+r_6)-\dfrac{|\mu|\sqrt{M^2-1}r_6^2}{1-r_6}.
       \end{equation*}
      If $M=1$, then $F_0$ is univalent in $\mathbb{D}$ and further if $\mu=0$, then $\mathscr{A}f(\mathbb{D})$ contains the disk $\mathbb{D}$. That is, in this case, the result is sharp for the function $f(z)=cz$ or $f(z)=\overline{cz}$ where $|c|=1$.
   \end{corollary}
 By taking $\lambda=1$ in Corollary \ref{C04BER}, we get the Landau theorem for the Libera transform of bounded functions.
   \begin{corollary}\label{CO6BER}
       For $M> 1$ and $\mu \in \mathbb{C}$ with $|\mu|\neq 1$, let $f$ be an analytic function in $\mathbb{D}$ with the representation \eqref{ftaylor} and $f'(0)=1$. If $|f(z)|\leq M$ for all $z\in \mathbb{D}$, then the function $F_1=\mathscr{L}f+\overline{\mu f}$ is univalent in the disk $\mathbb{D}_{r_7}$ and $F_1(\mathbb{D}_{r_7})$ contains the disk $\mathbb{D}_{R_7}$, where $r_7$ is the root in $(0,1)$ of the equation
       \begin{equation*}
           A_7(r):=|1-|\mu||-\sqrt{M^2-1}\bigg(\dfrac{2}{(1-r)^2}+\dfrac{2\log(1-r)}{r^2}+\dfrac{2}{r}+1+\dfrac{|\mu|r(2-r)}{(1-r)^2}\bigg)=0,
       \end{equation*}
       and 
       \begin{equation*}
           R_7:=|1-|\mu||r_7-\sqrt{M^2-1}\bigg(\dfrac{-2\log(1-r_7)}{r_7}-2-r_7+\dfrac{|\mu|r_7^2}{1-r_7}\bigg).
       \end{equation*}
           If $M=1$, then $F_1$ is univalent in $\mathbb{D}$ and further if $\mu=0$, then $\mathscr{L}f(\mathbb{D})$ contains the disk $\mathbb{D}$. That is, in this case, the result is sharp for the function $f(z)=cz$ or $f(z)=\overline{cz}$ where $|c|=1$.
   \end{corollary}

Currently, we have established several Landau-type theorems related to the function $F_\lambda$, which is associated with the Bernardi transform applied to the analytic function.
 Now it is time to explore the more generalized setting. That is, next we have the following sharp result, which gives a Landau-type theorem for the Bernardi transform of a harmonic function.
  \begin{theorem}\label{T3BER}
    For $\lambda>-1$, let $f=h+\overline{g}$ be a harmonic function defined in $\mathbb{D}$ with the series representation \eqref{fharmonic}  with $\lambda_f(0)=1$.
   If $|a_k|+ |b_k| \leq \Psi(k)$  for all $k=1,2,\dots$, where $\Psi$ satisfies \eqref{conditionpsi}, then $\mathscr{B}_\lambda f$ is univalent in the disk  $\mathbb{D}_{r_{8}}$ and $\mathscr{B}_\lambda f(\mathbb{D}_{r_{8}})$ contains the disk $\mathbb{D}_{R_{8}}$, where $r_{8}$ is the root in $(0,1)$ of the equation
   \begin{equation}\label{A5}
       A_{8}(r):= 1- \sum_{k=2}^\infty \dfrac{\lambda+1}{\lambda+k}k \Psi(k) r^{k-1}=0, ~ \text{and} ~  R_{8}:= r_{8}-\sum_{k=2}^\infty \dfrac{\lambda+1}{\lambda+k} \Psi(k) r_{8}^k.
   \end{equation}
   The result is sharp for the function $g_\Psi$ given by
   \begin{equation}\label{GPSI}
    g_\Psi(z):=z-\dfrac{1}{2}\bigg(\sum_{k=2}^\infty \Psi(k)z^k+\overline{\sum_{k=2}^\infty \Psi(k) z^k}\bigg), \quad z\in \mathbb{D}.
\end{equation}
 \end{theorem}

By taking the function $\Psi(k)=k$ in Theorem \ref{T3BER},  we obtain the following sharp version of the Landau theorem associated with the Bernardi operator in the case of harmonic functions, which is analogous to Corollary \ref{C01BER}.

        \begin{corollary}\label{CO7BER} For $\lambda>-1$, let $f=h+\overline{g}$ be a harmonic function defined in $\mathbb{D}$ with the series representation \eqref{fharmonic}  with $\lambda_f(0)=1$. 
   If $|a_k|+|b_k|\leq k, $ for $k=2,3,\dots,$
   then $\mathscr{B}_\lambda f$ is univalent in the disk  $\mathbb{D}_{r_{9}}$ and $\mathscr{B}_\lambda f(\mathbb{D}_{r_{9}})$ contains the disk $\mathbb{D}_{R_{9}}$, where $r_{9}$ is the root in $(0,1)$ of the equation
   \begin{equation}\label{A7}
       A_{9}(r):= 1- \sum_{k=2}^\infty \dfrac{\lambda+1}{\lambda+k}k^2r^{k-1}=0, ~ \text{and} ~  R_{9}:= r_{9}-\sum_{k=2}^\infty \dfrac{\lambda+1}{\lambda+k} kr_{9}^k.
   \end{equation}
   The result is sharp for the function $g_s$ given by
   \begin{equation}\label{GS}
    g_s(z):=\dfrac{z(3z^2-6z+2)}{2(1-z)^2}-\overline{\dfrac{z^2(2-z)}{2(1-z)^2}}=z-\dfrac{1}{2}\bigg(\sum_{k=2}^\infty kz^k+\overline{\sum_{k=2}^\infty kz^k}\bigg), \quad z\in \mathbb{D}.
\end{equation}
\end{corollary}
\begin{table}[http]
\centering
\small
\resizebox{0.99\textwidth}{!}{\begin{tabular}{|c| c| c| c| c| c| c| c| c|c| c|c|c|c|}
\hline

$\lambda$ &  -0.166 & -0.25 & -0.5 & 0 & 0.5 & 1 & 1.5 & 2 & 3 & 4 & 5 \\
\hline 
 $r_9$ & 0.1981 & 0.2075 & 0.2510 & 0.1835 & 0.1575 & 0.1438 & 0.1353 & 0.1294 & 0.1220 & 0.1175 & 0.1144 \\
 \hline
 $R_9$ & 0.1096 & 0.1153 & 0.1420 & 0.1010 & 0.0859 & 0.0781 & 0.0733 & 0.0700 & 0.0659 & 0.0634 & 0.0617\\
 \hline
\end{tabular}}
\caption{The values of $r_9$ and $R_9$ for different values of $\lambda$}
\end{table}

Observe that the Alexander transform of the function $g_s$ is given by
\begin{equation*}
  \mathscr{A}  g_s(z)=z-\dfrac{1}{2} \bigg(\sum_{k=2}^\infty z^k+\overline{\sum_{k=2}^\infty z^k}\bigg)=\dfrac{z(2-3z)}{2(1-z)}-\overline{\dfrac{z^2}{2(1-z)}}.
\end{equation*}
Moreover, simple computations give
\begin{align*}
   | J_{\mathscr{A}g_s}(z)|&=\bigg|\bigg|\dfrac{3z^2-6z+2}{2(1-z)^2}\bigg|^2 -\bigg|\dfrac{z(2-z)}{2(1-z)^2}\bigg|^2\bigg|\\
   &\leq \bigg|\bigg|\dfrac{3z^2-6z+2}{2(1-z)^2}\bigg|+\bigg|\dfrac{z(2-z)}{2(1-z)^2}\bigg|\bigg| \times \bigg|\dfrac{3z^2-6z+2-z(2-z)}{2(1-z)^2}\bigg|\\
   &=\bigg|\bigg|\dfrac{3z^2-6z+2}{2(1-z)^2}\bigg|+\bigg|\dfrac{z(2-z)}{2(1-z)^2}\bigg|\bigg| \times \bigg|\dfrac{4z^2-8z+2}{2(1-z)^2}\bigg|
\end{align*}
Since $1-1/\sqrt{2}$ is a root of the quadratic equation $2x^2-4x+1=0$, we get $J_{\mathscr{A}g_s}(1-1/\sqrt{2})=0$. Also, we have $\mathscr{A}g_s(1-1/\sqrt{2})=3-2\sqrt{2}$. Hence,
by taking $\lambda=0$ in Corollary \ref{CO7BER}, we have the following Landau theorem for the Alexander transforms. In fact, the following result extends the Landau theorem for the Alexander transform of analytic functions (Corollary \ref{C02BER}) to the case of harmonic functions, without changing the radii.
\begin{corollary}\label{CO8BER}  Let $f=h+\overline{g}$ be a harmonic function defined in $\mathbb{D}$ with the series representation \eqref{fharmonic}  with $\lambda_f(0)=1$.
   If $|a_k|+|b_k|\leq k, $ for $k=2,3,\dots,$  then $\mathscr{A} f$ is univalent in the disk  $\mathbb{D}_{1-1/\sqrt{2}}$ and $\mathscr{A} f(\mathbb{D}_{1-1/\sqrt{2}})$ contains the disk $\mathbb{D}_{3-2\sqrt{2}}$.
  The result is sharp for the function $g_s$ given by \eqref{GS}.
   \end{corollary}
    Putting $\lambda=1$ in Corollary \ref{CO7BER} and using Lemma \ref{identitieslemma},  we get the following result, which gives the Landau theorem for the Libera transform of harmonic functions.
   \begin{corollary}\label{CO9BER}  Let $f=h+\overline{g}$ be a harmonic function defined in $\mathbb{D}$ with the series representation \eqref{fharmonic}  with $\lambda_f(0)=1$.
    If $|a_k|+|b_k|\leq k, $ for $k=2,3,\dots,$ then $\mathscr{L} f$ is univalent in the disk  $\mathbb{D}_{r_{10}}$ and $\mathscr{L}f(\mathbb{D}_{r_{10}})$ contains the disk $\mathbb{D}_{R_{10}}$, where $r_{10}$ is the root in $(0,1)$ of the equation
   \begin{equation*}
       A_{10}(r):=2-\dfrac{2r}{(1-r)^2}+\dfrac{2\log(1-r)}{r^2}+\dfrac{2}{r}=0, 
   \end{equation*}
   and 
   \begin{equation*}
       R_{10}:=r_{10}-\dfrac{2r_{10}}{1-r_{10}}-\dfrac{2\log(1-r_{10{}})}{r_{10}^2}-\dfrac{2}{r_{10}{}}-1.
   \end{equation*}
   The result is sharp for the function $g_s$ given by \eqref{GS}.
\end{corollary}
The following figure visualizes the mapping properties of the function $g_s$ and its Alexander transform, where $g_s$ is the function given in \eqref{GS}.
   \begin{figure}[H]
    \centering

    \begin{subfigure}[b]{0.35\textwidth}
        \centering
        \includegraphics[width=\textwidth]{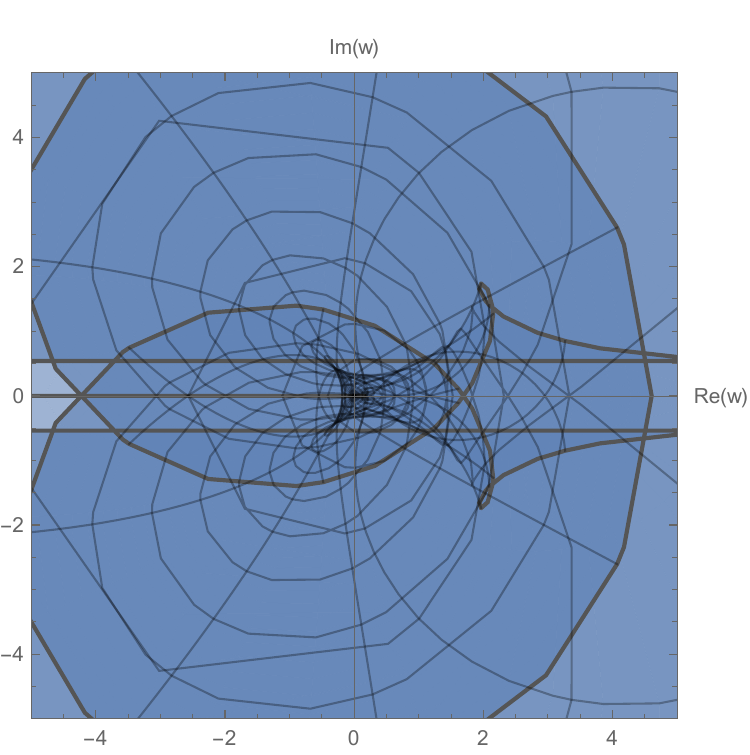}
        \caption{Image of $\mathbb{D}$ under $g_s$}
        \label{fig:f2.1}
    \end{subfigure}
    \hfill
    \begin{subfigure}[b]{0.35\textwidth}
        \centering
        \includegraphics[width=\textwidth]{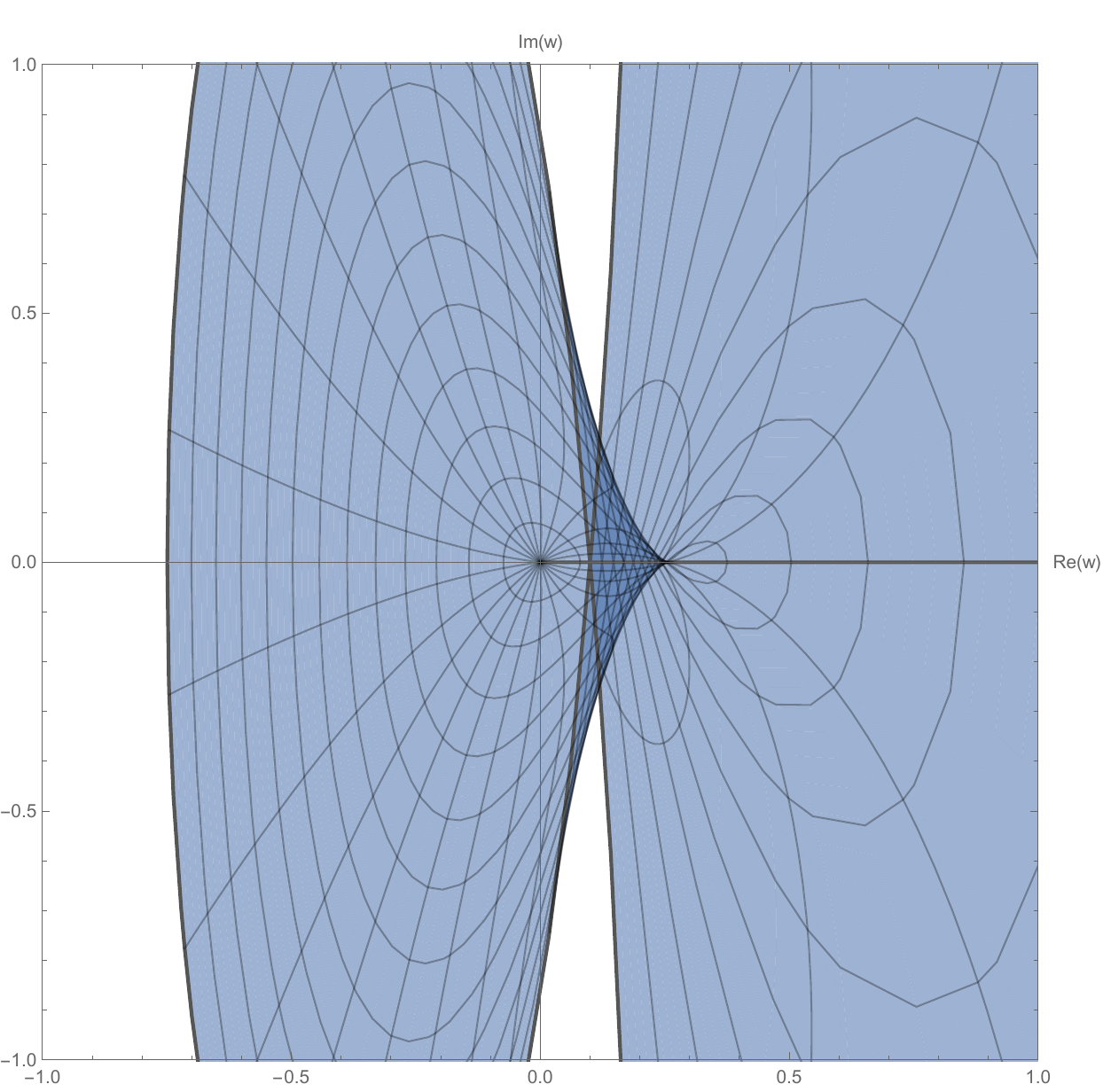}
        \caption{Image of $\mathbb{D}$ under $\mathscr{A}g_s$}
        \label{fig:F2.1}
    \end{subfigure}

    \vspace{0.5cm}

    \begin{subfigure}[b]{0.35\textwidth}
        \centering
        \includegraphics[width=\textwidth]{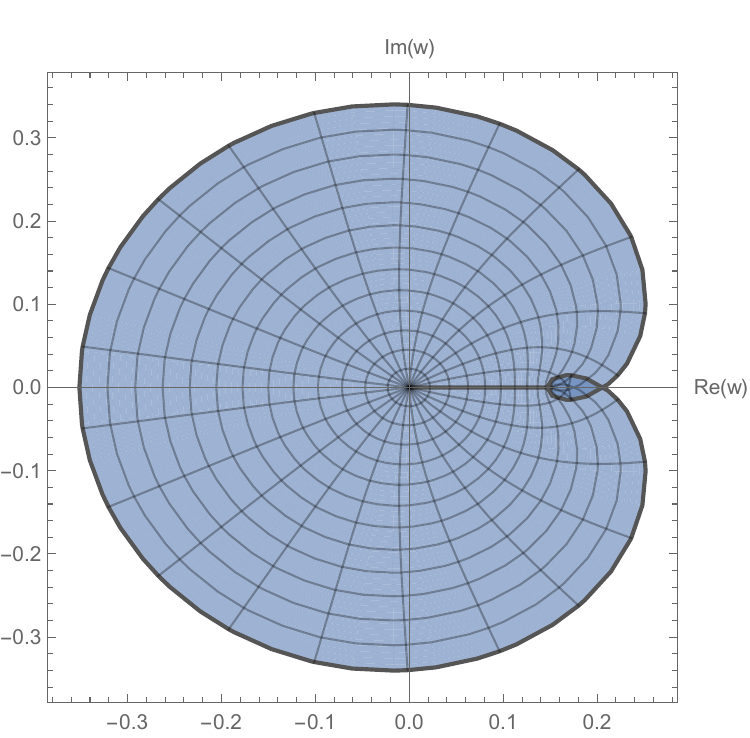}
        \caption{Image of $\mathbb{D}_{1-1/\sqrt{2}}$ under $g_s$}
        \label{fig:f2.2}
    \end{subfigure}
    \hfill
    \begin{subfigure}[b]{0.35\textwidth}
        \centering
        \includegraphics[width=\textwidth]{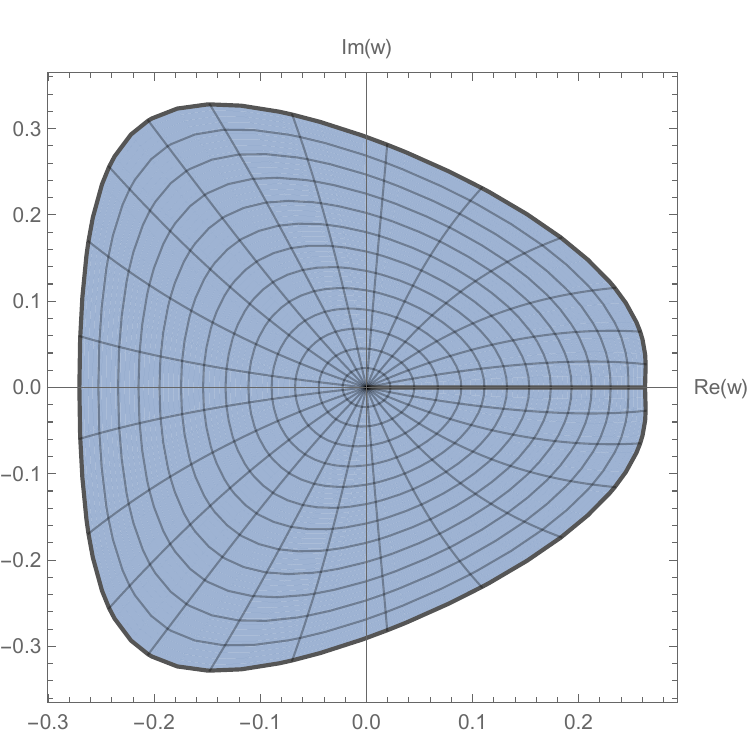}
        \caption{Image of $\mathbb{D}_{1-1/\sqrt{2}}$ under $\mathscr{A}g_s$}
        \label{fig:F2.2}
    \end{subfigure}

    \caption{Images of unit disk under $g_s$ and $\mathscr{A}g_s$ and its restriction to the univalent disk $\mathbb{D}_{1-1\sqrt{2}}$
    \label{fig:fourimages}}
\end{figure}
 As a consequence of Lemma \ref{L2}, by taking $\Psi(k)=\sqrt{2(M^2-1})$ in Theorem \ref{T3BER}, we obtain the following result similar to Corollary \ref{C04BER}. In fact, in Corollary \ref{C04BER}, if we take $\mu=0$, both the radii are the same for the case of analytic functions. In other words, the next Corollary extends Corollary \ref{C04BER} to the harmonic Bernardi operator. The sharpness part follows directly from Lemma \ref{L2} and Proposition \ref{P1BER} since we have $\mathscr{B}_\lambda f=f$ or $\mathscr{B}_\lambda f=f$, where $f=cz$ or $f=\overline{cz}$ in the case of $M=1$.
\begin{corollary}\label{CO10BER}
    For $\lambda>-1$ and $M> 1$, let $f=h+\overline{g}$ be a harmonic function defined in $\mathbb{D}$ with the series representation \eqref{fharmonic}  with $|f(z)|<M$ for all $z \in \mathbb{D}$ and $\lambda_f(0)=1$.
   Then $\mathscr{B}_\lambda f$ is univalent in the disk  $\mathbb{D}_{r_{11}}$ and $\mathscr{B}_\lambda f(\mathbb{D}_{r_{11}})$ contains the disk $\mathbb{D}_{R_{11}}$, where $r_{11}$ is the root in $(0,1)$ of the equation
   \begin{equation*}
      A_{11}(r)=1-\sqrt{2M^2-2}\sum_{k=2}^\infty \dfrac{\lambda+1}{\lambda+k} kr^{k-1}=0,
    \end{equation*}
    and
    \begin{equation*}
        R_{11}=r_{11}-\sqrt{2M^2-2}\sum_{k=2}^\infty \dfrac{\lambda+1}{\lambda+k}r_{11}^k.
    \end{equation*}
   If $M=1$, then $\mathscr{B}_\lambda f$ is univalent in $\mathbb{D}$ and $\mathscr{B}_\lambda f(\mathbb{D})$ contains the disk $\mathbb{D}$. That is, in this case, the result is sharp for the function $f(z)=cz$ or $f(z)=\overline{cz}$ where $|c|=1$.
\end{corollary}
\begin{table}[http]
\centering
\small
\resizebox{0.99\textwidth}{!}{\begin{tabular}{|c| c| c| c| c| c| c| c| c|c| c|c|c|c|c|}
\hline
$M$ & 1.1 & 1.1 &1.1 &1.1 &1.1 & 1.1 &2 &2&2&2&2&2\\
\hline
$\lambda$ &  0 & 1 & 2 & 3 & 4 & 5 &  0 & 1 & 2 & 3 & 4 & 5 \\
\hline 
 $r_{11}$ & 0.6067 & 0.5138 & 0.4741 & 0.4520 & 0.4379 & 0.4281 & 0.2898 & 0.2286 & 0.2061 & 0.1945 & 1873 & 1825  \\
 \hline
 $R_{11}$ & 0.3951 & 0.3237 & 0.2955 & 0.2804 & 0.2709 & 0.2644 & 0.1614 & 0.1253 & 0.1125 & 0.1059 & 0.1019 & 0.0992 \\
 \hline
\end{tabular}}
\caption{The values of $r_{11}$ and $R_{11}$ for different values of $\lambda$ and $M$}
\end{table}
By taking $\lambda=0$, Corollary \ref{CO10BER} reduces to the following result.
\begin{corollary}\label{CO11BER}
    For  $M> 1$, let $f=h+\overline{g}$ be a harmonic function defined in $\mathbb{D}$ with the series representation \eqref{fharmonic}  with $|f(z)|<M$ for all $z \in \mathbb{D}$ and $\lambda_f(0)=1$.
   Then $\mathscr{A} f$ is univalent in the disk  $\mathbb{D}_{r_{12}}$ and $\mathscr{A} f(\mathbb{D}_{r_{12}})$ contains the disk $\mathbb{D}_{R_{12}}$, where 
   \begin{equation*}
       r_{12}:=\dfrac{1}{1+\sqrt{2M^2-2}}, ~ \text{and} ~  R_{12}:= 1+\sqrt{2M^2-2}\log\bigg(\dfrac{\sqrt{2M^2-2}}{1+\sqrt{2(M^2-1})}\bigg).
   \end{equation*}
   If $M=1$, then $\mathscr{A} f$ is univalent in $\mathbb{D}$ and $\mathscr{A} f(\mathbb{D})$ contains the disk $\mathbb{D}$. That is, in this case, the result is sharp for the function $f(z)=cz$ or $f(z)=\overline{cz}$ where $|c|=1$.
\end{corollary}
Similarly, if we take $\lambda=1$, Corollary \ref{CO10BER} gives the following result.
\begin{corollary}\label{CO12BER}
    For  $M> 1$, let $f=h+\overline{g}$ be a harmonic function defined in $\mathbb{D}$ with the series representation \eqref{fharmonic}  with $|f(z)|<M$ for all $z \in \mathbb{D}$ and $\lambda_f(0)=1$.
   Then $\mathscr{L} f$ is univalent in the disk  $\mathbb{D}_{r_{13}}$ and $\mathscr{L} f(\mathbb{D}_{r_{13}})$ contains the disk $\mathbb{D}_{R_{13}}$, where 
   \begin{equation*}
       r_{13}:=1-\sqrt{2M^2-2}\bigg(\dfrac{2r}{1-r}+\dfrac{2\log(1-r)}{r^2}+\dfrac{2}{r}+1\bigg)=0,
   \end{equation*}
   and
   \begin{equation*}
       R_{13}:=r_{13}+\sqrt{2M^2-2}\bigg(\dfrac{2\log(1-r_{13})}{r_{13}}+2+r_{13}\bigg).
   \end{equation*}
   If $M=1$, then $\mathscr{L} f$ is univalent in $\mathbb{D}$ and $\mathscr{L} f(\mathbb{D})$ contains the disk $\mathbb{D}$. That is, in this case, the result is sharp for the function $f(z)=cz$ or $f(z)=\overline{cz}$ where $|c|=1$.
\end{corollary}

\iffalse\begin{figure}[H]
    \centering

    \begin{subfigure}[b]{0.40\textwidth}
        \centering
        \includegraphics[width=\textwidth]{fsunderd.pdf}
        \caption{Image of $\mathbb{D}$ under $f_s$}
        \label{fig:f1}
    \end{subfigure}
  \vspace{0.5cm}
    \hfill
    \begin{subfigure}[b]{0.40\textwidth}
        \centering
        \includegraphics[width=\textwidth]{Afsunderd.pdf}
        \caption{Image of $\mathbb{D}$ under $\mathscr{A}f_s$}
        \label{fig:F1}
    \end{subfigure}

    \vspace{0.5cm}

    \begin{subfigure}[b]{0.40\textwidth}
        \centering
        \includegraphics[width=\textwidth]{fsunderdu.pdf}
        \caption{Image of $\mathbb{D}_{1-1/\sqrt{2}}$ under $f_s$}
        \label{fig:f2}
    \end{subfigure}
    \hfill
    \begin{subfigure}[b]{0.40\textwidth}
        \centering
        \includegraphics[width=\textwidth]{afsunderdu.pdf}
        \caption{Image of $\mathbb{D}_{1-1/\sqrt{2}}$ under $\mathscr{A}f_s$}
        \label{fig:F2}
    \end{subfigure}

    \caption{Images of unit disk under $f_s$ and $\mathscr{A}f_s$ and its restriction to the univalent disk $\mathbb{D}_{1-1\sqrt{2}}$}
    \label{fig:fourimages2}
\end{figure}\else

\subsection{The Ces\`aro Operator}
    As we have seen in Section 2,  the univalence of $f$ is not sufficient for $\mathscr{C}f$ to be univalent in $\mathbb{D}$; it is natural to study under what radius and what conditions on $f$, the corresponding function $\mathscr{C}f$ is univalent. Thus, using a similar hypothesis on the coefficients as in Theorem \ref{T3BER}, we can ask the question of whether it is even possible to obtain a Landau-type theorem for $\mathscr{C}f$. The following result shows that it does. However, the sharpness is not obtained.

\begin{theorem}\label{T1CES}
    Let $f=h+\overline{g}$ be a harmonic function in $\mathbb{D}$ with the series representation \eqref{fharmonic} and $\lambda_f(0)=1$. If $|a_k|+|b_k|\leq \Psi(k)$ for all $k=1,2,\dots,$ where $\Psi$ satisfies \eqref{conditionpsi},  then $\mathscr{C}f$ is univalent in the disk $\mathbb{D}_{\xi_1}$ and $\mathscr{C}f(\mathbb{D}_{\xi_1})$ contains the disk $\mathbb{D}_{\varrho_1}$, where $\xi_1$ is the  root in $(0,1)$ of the equation 
    \begin{equation}\label{B3}
        B_1(r):= \dfrac{1}{2}-\sum_{k=2}^\infty \dfrac{k}{k+1} \sum_{n=1}^k \Psi(n) r^{k-1},
    \end{equation}
    and
    \begin{equation}\label{RHO3}
       \varrho_1:= \dfrac{\xi_1}{2}-\sum_{k=2}^\infty \dfrac{1}{k+1}\sum_{n=1}^k \Psi(n) \xi_1^k.
    \end{equation}
\end{theorem}

Similar to the case of the Bernardi operator, now we move on to the special subcases of Theorem \ref{T1CES}. Observe that if $\Psi(n)$ is replaced by $n$ in \ref{B3}, we have
\begin{align*}
    \dfrac{1}{2}-\sum_{k=2}^\infty \dfrac{k}{k+1} \sum_{n=1}^k \Psi(n) r^{k-1}&= \dfrac{1}{2}-\sum_{k=2}^\infty \dfrac{k}{k+1} \sum_{n=1}^k n r^{k-1}\\
    &=\dfrac{1}{2}\bigg(1-\sum_{k=2}^\infty k^2r^{k-1}\bigg)\\
    &=\dfrac{1}{2}\bigg(2-\dfrac{1+r}{(1-r)^3}\bigg).
\end{align*}
That is, by taking $\Psi(k)=k$, for all $k=2,3,\dots$ in Theorem \ref{T1CES}, we get a Landau-type theorem as follows.
\begin{corollary}\label{C01CES}
    Let $f=h+\overline{g}$ be a harmonic function in $\mathbb{D}$ with the series representation \eqref{fharmonic} and $\lambda_f(0)=1$. If $|a_k|+|b_k| \leq k$ for each $k=1,2,3,\dots$, then $\mathscr{C}f$ is univalent in the disk $\mathbb{D}_{\xi_2}$ and $\mathscr{C}f(\mathbb{D}_{\xi_2})$ contains the disk $\mathbb{D}_{\varrho_2}$, where $\xi_2\approx0.1642$, is the  root in $(0,1)$ of the equation 
    \begin{equation}\label{B4}
        B_2(r):= 2(1-r)^3-(1+r)=0, ~\text{and}  ~  \varrho_2:=\xi_2-\dfrac{\xi_2}{2(1-\xi_2)^2}\approx0.1157.
    \end{equation}
\end{corollary}
\begin{remark}
    In \cite{GA70}, Gavrilov showed that if $f$ is analytic in $\mathbb{D}$ with $|a_k|\leq k$, then $f$ is starlike in the disk $\mathbb{D}_{\xi_2}$, where $\xi_2$ is as in Corollary \ref{C01CES}. Recently, the radius of starlikeness of the harmonic analog of the Ces\`aro operator has been obtained in \cite{HU25}, which is also $\xi_2$. Since the starlikeness of $f$ implies its univalency, our result in Corollary \ref{C01CES} matches with the result in \cite{HU25}.
\end{remark}

   It is interesting to note that, unlike the Bernardi operator, the boundedness of $f$ itself is not sufficient for $\mathscr{C}f$ to be bounded. For instant, consider the function $f(z)=z$, for $z \in \mathbb{D}$. One can easily see that
    \begin{equation}\label{cesaroz}
        \mathscr{C}f(z)=\sum_{k=1}^\infty \dfrac{1}{k+1} z^k=\sum_{k=0}^\infty \dfrac{1}{k+1}z^k -1=-\dfrac{\log(1-z)}{z}-1,
    \end{equation}
    which is clearly unbounded on $\mathbb{D}$. Since there are several results in the literature regarding the Landau theorem for bounded harmonic functions, it is natural to ask whether a Landau-type theorem exists for the Ces\`aro transform of a bounded function, and we have the following result, which confirms it affirmatively. We use Lemma \ref{identitieslemma} for the computations.
    \begin{corollary}\label{CO2CES}
     For $M> 1$,  let $f=h+\overline{g}:\mathbb{D} \to \mathbb{C}$ be a harmonic function with the representation \eqref{fharmonic}. If $|f(z)|<M$ for all $z \in \mathbb{D}$ and $f(0)=0=\lambda_f(0)-1$, then $\mathscr{C}f$ is univalent on $\mathbb{D}_{\xi_3}$ and $\mathscr{C}f(\mathbb{D}_{\xi_3})$ contains the disk $\mathbb{D}_{\varrho_3}$, where $\xi_3$ is the root in $(0,1)$ of the equation
    \begin{equation*}
         B_3(r):=\dfrac{1}{2}-\sqrt{2M^2-2}\bigg(\dfrac{r}{(1-r)^2}-\dfrac{\log(1-r)}{r^2}-\dfrac{1}{r}-\dfrac{1}{2}\bigg),
    \end{equation*}
    and 
    \begin{equation*}
        \varrho_3:=\dfrac{\xi_3}{2}-\sqrt{2M^2-2}\bigg(\dfrac{\xi_3^2}{1-\xi_3}+\dfrac{\log(1-\xi_3)}{\xi_3}+1+\dfrac{\xi_3}{2}\bigg).
    \end{equation*}
    If $M=1$, then $\mathscr{C}f$ is univalent in $\mathbb{D}$ and $\mathscr{C}f(\mathbb{D})$ contains the disk $\mathbb{D}_{1-\log 2}$ and is sharp for the function $f(z)=cz$ or $f(z)=\overline{cz}$ where $|c|=1$.
\end{corollary}
\begin{table}[H]
\centering
\small
\resizebox{0.99\textwidth}{!}{\begin{tabular}{|c| c| c| c| c| c| c| c| c|c| c|c|c|}
\hline
 $M$ & 1.1 & 1.2 & 1.3 & 1.4 & 1.5 & 2.0 & 2.1 & 2.2 & 2.3 & 2.4 & 2.5 &  3 \\
\hline

$\xi_3$ &  0.3066 & 0.2458 & 0.2119 & 0.1889 & 0.1717 & 0.1225 & 0.1163 & 0.1107 & 0.1058 & 0.1013 &0.0972 & 0.0811\\
\hline 
 $\varrho_3$ & 0.0919 & 0.0709 & 0.0599 & 0.0527 & 0.0474 & 0.0328 & 0.0310 & 0.0295 & 0.0281 & 0.0268 & 0.0257 & 0.0212 \\
 \hline
\end{tabular}}
\caption{The values of $\xi_3$ and $\varrho_2$ for different values of $M$}
\end{table}
\subsection{The Volterra Operator}
   Next, we move on to the univalence of the Volterra-type operator. In fact, we have the following Landau-type theorem for the Volterra operator.
    \begin{theorem}\label{T1VOL}
        For $M>1$, let $\phi$ be an analytic function defined on $\mathbb{D}$, which is bounded by $M$, with the series representation as in \eqref{ftaylorvolt}, and  $f=h+\overline{g}$ be a harmonic function in $\mathbb{D}$ with the representation \eqref{fharmonic} in $\mathbb{D}$. If $|a_k|+|b_k|\leq \Psi(k)$, where $\Psi(k)$ satisfies \eqref{conditionpsi}, then $\mathscr{V}_\phi f$ is univalent in the disk $\mathbb{D}_{\eta_1}$ and $\mathscr{V}_\phi f(\mathbb{D}_{\eta_1})$ contains the disk $\mathbb{D}_{\zeta_1}$, where $\eta_1$ is the root in $(0,1)$ of the equation 
    \begin{equation}
        P_1(r):=1-\sum_{k=2}^\infty \bigg(\sqrt{M^2-1}k +\Psi(k-1) +\sqrt{M^2-1}\sum_{n=1}^{k-2}(k-n) \Psi(n) \bigg) r^{k-1}=0,
    \end{equation}
    and 
    \begin{equation}
       \zeta_1:=\eta_1-\sum_{k=2}^\infty\bigg( \sqrt{M^2-1}+\dfrac{1}{k} \Psi(k-1) +\sqrt{M^2-1} \sum_{n=1}^{k-2} (k-n) \Psi(n)\bigg) \eta_1^k.
    \end{equation}
    \end{theorem}
   
 Applying the coefficient estimate as in Corollary \ref{CO7BER}, we obtain the following immediate result from Theorem \ref{T1VOL}.
\begin{corollary}\label{CO1VOL}
     For $M\geq 1$, let $\phi$ be an analytic function defined on $\mathbb{D}$, which is bounded by $M$, with the series representation as in \eqref{ftaylorvolt} and  $f=h+\overline{g}$ be a harmonic function in $\mathbb{D}$ with the representation \eqref{fharmonic} in $\mathbb{D}$. If $|a_k|+|b_k|\leq k$ for $k=2,3,\dots$, then $\mathscr{V}_\phi f$ is univalent in the disk $\mathbb{D}_{\eta_2}$ and $\mathscr{V}_\phi f(\mathbb{D}_{\eta_2})$ contains the disk $\mathbb{D}_{\zeta_2}$, where $\eta_2$ is the root in $(0,1)$ of the equation 
    \begin{equation}
        P_2(r):=6(1-r)^4-6r(1-r)^2-C_M(3r^3-8r^2+8r)=0
    \end{equation}
    and 
    \begin{equation}
       \zeta_2:=-\log(1-\eta_2)-\dfrac{\eta_2^2}{1-\eta_2}-C_M \bigg(\dfrac{2\eta_2^4-2\eta_2^3+\eta_2}{(1-\eta_2)^4}\bigg),
    \end{equation}
    with $C_M:=\sqrt{M^2-1}$. In particular, if $M=1$, then $\mathscr{V}_\phi f$ is univalent in the disk $\mathbb{D}_{\frac{3-\sqrt{5}}{2}}$ and $\mathscr{V}_\phi f(\mathbb{D}_{\frac{3-\sqrt{5}}{2}})$ contains the disk $\mathbb{D}_{\rho_2^*}$, where 
    \begin{equation*}
        \zeta_2^*:=\log\bigg(\dfrac{\sqrt{5}+1}{2}\bigg)-\dfrac{\sqrt{5}-1}{2}\approx 0.09985.
    \end{equation*}
   
\end{corollary}
\begin{table}[H]
\centering
\small
\resizebox{0.99\textwidth}{!}{\begin{tabular}{|c| c| c| c| c| c| c| c| c|c| c|c|c|c|c|}
\hline
 $M$ & 1.1 & 1.2 & 1.3 & 1.4 & 1.5 & 2 & 2.1 & 2.2 & 2.3 & 2.4 & 2.5 & 3 \\
\hline

$\eta_2$ & 0.3135 & 0.2626 & 0.2323 & 0.2107 & 0.1940 & 0.1434 & 0.1367 & 0.1307 & 0.1253 & 0.1203 & 0.1158 & 0.0977 \\
\hline 
 $\zeta_2$ & 0.1106 & 0.1168 & 0.1139 & 0.1093 & 0.1045 & 0.0845 & 0.0813 & 0.0784 & 0.0756 & 0.0731 & 0.0707 & 0.0609\\
 \hline
\end{tabular}}
\caption{The values of $\eta_2$ and $\zeta_2$ for different values of $M$}
\end{table}
\begin{remark}
    Observe that for the case $M=1$ in Corollary \ref{CO1VOL}, due to Lemma \ref{L2} the function $\phi$ becomes $cz$, for $|c|=1$. Let $f$ be an analytic function in $\mathbb{D}$ with the series representation \eqref{ftaylorvolt} with $a_0=1$ and $|a_k|\leq k$. In this case, we have
    \begin{equation*}
        ( \mathscr{V}_\phi f)'(z)=cf=c\bigg(1+\sum_{k=2}^\infty a_k z^k\bigg).
    \end{equation*}
    Now, for $|z|=r<\dfrac{3-\sqrt{5}}{2}$, we can verify that
    \begin{align*}
        |f(z)-1|&\leq \sum_{k=2}^\infty k r^k\leq \dfrac{r}{(1-r)^2}<1,
    \end{align*}
    which implies 
    \begin{equation*}
        \real (\mathscr{V}_\phi f)'(z)=c\real f(z)>0, \quad z \in \mathbb{D}_{\frac{3-\sqrt{5}}{2}}.
    \end{equation*}
    From the well-known Noshiro-Warschawski theorem \cite[Theorem 2.16]{DU83}, we obtain the univalence of $\mathscr{V}_\phi f$ in the disk $\mathbb{D}_{\frac{3-\sqrt{5}}{2}}$, which is matching with the Landau radius we obtained for the case of $M=1$ in Corollary \ref{CO1VOL}.
\end{remark}
For the Volterra transformation of a bounded harmonic function, using the coefficient estimate from Lemma \ref{L2}, we get the following Landau-type theorem.
\begin{corollary}\label{CO2VOL}
      For $M,\Lambda>1$, let $\phi$ be an analytic function defined on $\mathbb{D}$, which is bounded by $M$, with the series representation as in \eqref{ftaylorvolt} and  $f=h+\overline{g}$ be a harmonic function in $\mathbb{D}$ with the representation \eqref{fharmonic} in $\mathbb{D}$. If $|f(z)|\leq \Lambda$, for all $z \in \mathbb{D}$, then $\mathscr{V}_\phi f$ is univalent in the disk $\mathbb{D}_{\eta_3}$ and $\mathscr{V}_\phi f(\mathbb{D}_{\eta_3})$ contains the disk $\mathbb{D}_{\zeta_3}$, where $\eta_3$ is the root in $(0,1)$ of the equation 
    \begin{equation}
          P_3(r):=(1-r)^3-C_M r(2-r)(1-r)-Q_\Lambda r(1-r)^2-C_M Q_\Lambda r^2=0,
    \end{equation}
    and 
    \begin{equation}
       \zeta_3:=\eta_3-\dfrac{C_M\eta_3^2}{1-\eta_3}+Q_\Lambda(\log(1-\eta_3)+\eta_3)-\dfrac{C_M Q_\Lambda\eta_3^3(2-\eta_3)}{(1-\eta_3)^3},
    \end{equation}
    with $C_M:=\sqrt{M^2-1}$ and $Q_\Lambda:=\sqrt{2\Lambda^2-2}$. If $M=1=\Lambda$, then $\mathscr{V}_\phi f$ is univalent in $\mathbb{D}$ and $\mathscr{V}_\phi f(\mathbb{D})=\mathbb{D}$. That is, in this case, the result is sharp.
\end{corollary}
\begin{table}[H]
\centering
\small
\resizebox{0.99\textwidth}{!}{\begin{tabular}{|c| c| c| c| c| c| c| c| c|c|c|c|c| }
\hline
 $M$ & 1.1 & 1.2 & 1.3 & 1.4 & 1.5 & 2 & 2.1 & 2.2 & 2.3 & 2.4 & 2.5 & 3 \\
\hline
$\Lambda$ & 1.1 & 1.1 & 1.1 & 1.2 & 1.2 & 1.2 & 1.3 & 1.3 & 1.3 & 1.4 & 1.4 & 1.4 \\
\hline
$\eta_3$ & 0.3408 & 0.2956 & 0.2675 & 0.2305 & 0.2162 & 0.1700 & 0.1574 & 0.1519 & 0.1468 & 0.1380 & 0.1339 &0.1170 \\
\hline 
 $\zeta_3$ & 0.1697 & 0.1460 & 0.1317 & 0.1085 & 0.1018 & 0.0804 & 0.0726 & 0.0702 & 0.0680 & 0.0628 & 0.0610 & 0.0537\\
 \hline
\end{tabular}}

\resizebox{0.99\textwidth}{!}{\begin{tabular}{|c| c| c| c| c| c| c| c| c|c|c|c|c| }
\hline
 $M$ & 1.1 & 1.2 & 1.3 & 1.4 & 1.5 & 2 & 2.1 & 2.2 & 2.3 & 2.4 & 2.5 & 3 \\
\hline
$\Lambda$ & 2.1 & 2.1 & 2.1 & 2.2 & 2.2 & 2.2 & 2.3 & 2.3 & 2.3 & 2.4 & 2.4 & 2.4 \\
\hline
$\eta_3$ & 0.2084 & 0.1898 & 0.1774 & 0.1635 & 0.1560 & 0.1299 & 0.1236 & 0.1202 & 0.1170 & 0.1120 & 0.1092 &0.0976 \\
\hline 
 $\zeta_3$ & 0.0953 & 0.0840 & 0.0771 & 0.0702 & 0.0664 & 0.0546 & 0.0517 & 0.0503 & 0.0490 & 0.0467 & 0.0456 & 0.0409\\
 \hline
\end{tabular}}

\caption{The values of $\eta_3$ and $\zeta_3$ for different values of $M$ and $\Lambda$}
\end{table}

\subsection{The Hornich Operator}
 In \cite{PF75, PE04}, it is shown that for $|\gamma|\leq 1/4$, the function $\mathscr{H}_\gamma f$ is univalent in $\mathbb{D}$, provided $f$ is an analytic univalent function in $\mathbb{D}$. In other words, the class $\mathcal{S}$ is invariant under the map $\mathscr{H}_\gamma$ for all $|\gamma|\leq 1/4$. It has been observed in \cite{RO65} that for each $|\gamma|>1/3$ and $\gamma\neq 1$, there exists a function $f$ such that $\mathscr{H}_\gamma f$ is not univalent in $\mathbb{D}$. The problem of finding all $\gamma$ with $1/4<|\gamma|<1/3$ is still open. Here, we provide the radius of the largest disk where $\mathscr{H}_\gamma$ is univalent, provided $\gamma$ has no particular restriction other than $\gamma \in \mathbb{N}$. The result is as given below.
 
\begin{theorem}\label{T1HOR}
    For $\gamma \in\mathbb{N}$, let $f=h+\overline{g}$ be a harmonic function in $\mathbb{D}$ of the form \eqref{fharmonic}. If $\lambda_f(0)=1$ and $|a_k|+|b_k|\leq \Psi(k)$, for $k=2,3,\dots$, where $\Psi$ satisfies \eqref{conditionpsi},  then $\mathscr{H}_\gamma f$ is univalent in the disk $\mathbb{D}_{\rho_1}$ and $\mathscr{H}_\gamma f(\mathbb{D}_{\rho_1})$ contains the disk $\mathbb{D}_{\delta_1}$, where $\rho_1$ is root in $(0,1)$ of the equation
    \begin{equation}
        Q_1(r):=1-  \sum_{k=1}^\infty \sum_{k_1+\dots k_\gamma=k}\prod_{j=1}^\gamma (k_j+1) \Psi(k_j+1) r^k=0,  
    \end{equation}
    and
    \begin{equation}
        \delta_1:= \rho_1- \sum_{k=1}^\infty\sum_{k_1+\dots k_\gamma=k}\prod_{j=1}^\gamma (k_j+1) \Psi(k_j+1)\dfrac{\rho_1^{k+1}}{k+1}.
    \end{equation}
\end{theorem}

\medskip

Note that if we take $\Psi(k)=k$, then we have
\begin{align*}
    1-  \sum_{k=1}^\infty \sum_{k_1+\dots k_\gamma=k}\prod_{j=1}^\gamma (k_j+1) \Psi(k_j+1) r^k &=1-  \sum_{k=1}^\infty \sum_{k_1+\dots k_\gamma=k}\prod_{j=1}^\gamma (k_j+1)^2  r^k\\
    &=1-\bigg(\bigg(\sum_{k=0}^\infty (k+1)^2 r^k\bigg)^\gamma-1\bigg)\\
    &=2-\bigg(\dfrac{1+r}{(1-r)^3}\bigg)^\gamma.
\end{align*}
Thus, using the coefficient bound $|a_k|+|b_k|\leq k$, as a consequence of Theorem \ref{T2HOR}, we obtain the following result.
\begin{corollary}\label{T2HOR}
    For $\gamma \in \mathbb{N}$, let $f=h+\overline{g}$ be a harmonic function in $\mathbb{D}$ with the representation \eqref{fharmonic}. If $f(0)=0, \lambda_f(0)=1, |a_k|+|b_k|\leq k$,  for each $k=1,2,\dots$, then $\mathscr{H}_\gamma f$ is univalent in the disk $\mathbb{D}_{\rho_2}$ and $\mathscr{H}_\gamma f(\mathbb{D}_{\rho_2})$ contains the disk $\mathbb{D}_{\delta_2}$, where $\rho_2$ is the root in $(0,1)$ of the equation
    \begin{equation}
        Q_2(r):=2(1-r)^{3\gamma}-(1+r)^\gamma=0, \quad r \in (0,1),
    \end{equation}
    and 
    \begin{equation}
     \delta_2:=   2\rho_2-\int_0^{\rho_2} \bigg(\dfrac{1+r}{(1-r)^3}\bigg)^\gamma dr.
    \end{equation}
\end{corollary}

 \begin{table}[H]
\centering
\small
\resizebox{0.99\textwidth}{!}{\begin{tabular}{|c| c| c| c| c| c| c| c| c|c| c|c|c|c|c|}
\hline

$\gamma$ &  1& 2 & 3& 4 & 5 & 6 & 7 & 8 & 9 & 10 &11 &12\\
\hline 
 $\rho_2$ &0.1648 & 0.0846 & 0.0568 & 0.0428 & 0.0343 & 0.0286 & 0.0245 & 0.0215 & 0.0191 & 0.0172 & 0.0156 & 0.0143\\
 \hline
 $\delta_2$ & 0.0933 & 0.0475 & 0.0318 & 0.0239 & 0.0191 & 0.0160 & 0.0137 & 0.0120 & 0.0106 & 0.0096 & 0.0087 & 0.0080\\
 \hline
\end{tabular}}
\caption{The values of $r_5$ and $R_5$ for different values of $\lambda$}
\end{table}
Observe that in the case of the Bernardi and the Volterra operators, boundedness of $f$ implied the boundedness of the corresponding operators. But in the case of $\mathscr{H}_\gamma$, if we consider the function $f(z)=\sqrt{1-z}$ defined on $\mathbb{D}$, then we can easily verify that
\begin{equation*}
    \mathscr{H}_\gamma f(z)=\int_0^z \bigg(\dfrac{1}{2\sqrt{1-t}}\bigg)^\gamma dt=2^{-\gamma} \int_0^z (1-t)^{-\gamma/2} dt.
\end{equation*}
Hence the limiting value of $\mathscr{H}_\gamma f$ as $z$ goes to the boundary of $\mathbb{D}$ behaves similar to 
$$2^{-\gamma} \int_0^1 (1-t)^{-\gamma/2} dt,$$ which converges only if $\gamma<2$. Thus, it is natural to study the univalence of $\mathscr{H}_\gamma f$ in the case $f$ is bounded. In fact, we have the following Landau-type theorem for bounded harmonic functions in $\mathbb{D}$.
\begin{corollary}\label{CO1HOR}
    For $\gamma \in\mathbb{N}$ and $M>1$, let $f=h+\overline{g}$ be a harmonic function in $\mathbb{D}$ of the form \eqref{fharmonic}. If $a_0=1$, and $|f(z)|<M$ for all $z \in \mathbb{D}$, then $f$ is univalent in the disk $\mathbb{D}_{\rho_3}$ and $f(\mathbb{D}_{\rho_3})$ contains the disk $\mathbb{D}_{\delta_3}$, where $\rho_3$ is root in $(0,1)$ of the equation
    \begin{equation}
        Q_3(r):=1-(2M^2-2)^{\gamma/2}\bigg(\dfrac{1}{(1-r)^{2\gamma}}-1\bigg)=0,  
    \end{equation}
    and
    \begin{equation}
        \delta_3:=\rho_3-(2M^2-2)^{\gamma/2}\int_0^{\rho_3}\bigg(\dfrac{1}{(1-r)^{2\gamma}}-1\bigg)dr.
    \end{equation}
    For $M=1$, $\mathscr{H}_\gamma f$ is univalent in $\mathbb{D}$ and $\mathscr{H}_\gamma f(\mathbb{D})=\mathbb{D}$. That is, in this case, the result is sharp for the function $f(z)=cz$ or $f(z)=\overline{cz}$ with $|c|=1$.
\end{corollary}
\begin{table}[H]
\centering
\small
\resizebox{0.99\textwidth}{!}{\begin{tabular}{|c| c| c| c| c| c| c| c| c|c| c|c|c|c|c|}
\hline
 $M$ &1.1 & 1.1 & 1.1 & 1.1 & 1.1 & 1.2 & 1.2 & 1.2 & 1.2 & 1.2 & 1.3 & 1.3\\
\hline

$\gamma$ &  1& 2& 3& 4& 5 & 1 & 2 & 3 & 4 & 5 & 1 & 2\\
\hline 
 $\rho_3$ & 0.4394 & 0.2512 & 0.1754 & 0.1347 & 0.1093 & 0.3684 & 0.2053 & 0.1420 & 0.1085 & 0.0878 & 0.3263 & 0.1792 \\
 \hline
 $\delta_3$ & 0.2815 & 0.1552 & 0.1070 & 0.0816 & 0.0659 & 0.2258 & 0.1220 & 0.0835 & 0.0635 & 0.0512 & 0.1950 &0.1042\\
 \hline
\end{tabular}}
\resizebox{0.99\textwidth}{!}{\begin{tabular}{|c| c| c| c| c| c| c| c| c|c| c|c|c|c|c|}
\hline
 $M$ &1.3 & 1.3 & 1.3 & 1.4 & 1.4 & 1.4 & 1.4 & 1.4 & 1.5 & 1.5 &1.5 & 1.5\\
\hline

$\gamma$ &  3 & 4 & 5 & 1 & 2 & 3 & 4 & 5 & 1 & 2 & 3 & 4\\
\hline 
 $\rho_3$ & 0.1233 & 0.0940 & 0.0759 & 0.2965 & 0.1612 & 0.1106 & 0.0841 & 0.0679 & 0.2734 & 0.1476 & 0.1010 & 0.0767 \\
 \hline
 $\delta_3$ & 0.0710 & 0.0539 & 0.0434 & 0.1740 & 0.0923 & 0.0628 & 0.0475 & 0.0383 & 0.1583 & 0.0835 & 0.0567 &0.0429\\
 \hline
\end{tabular}}
\caption{The values of $\rho_3$ and $\delta_3$ for different values of $\mu$ and $\lambda$}
\end{table}

\section{Proofs of the Main Results}
In this section, we discuss the proofs of the main theorems that we stated in the preceding section. The proofs are arranged according to the operators under consideration. We begin with the proofs for the Bernardi operator.
\subsection{\bf Proof of Theorem \ref{T1BER}}
     Define $H_\lambda(z):=\mathscr{B}_\lambda f(z)$ and $G(z)=\mu f(z)$. It is clear from Lemma \ref{L2.2} that $H_\lambda$ is convex in $\mathbb{D}$. 
   Hence, by taking $\alpha=0$ in Lemma \ref{L2.1}, we can see that it is enough to show the function $F_\lambda=H_\lambda+\overline{G}$ is locally univalent in $\mathbb{D}$. That is, it suffices to prove that the Jacobian $J_{F_\lambda}(z)=|H_\lambda'(z)|^2-|G'(z)|^2>0$. Observe that 
   \begin{align*}\label{INEQ2.2}
     \nonumber  H_\lambda'(z)&= \dfrac{\lambda+1}{z^\lambda} \dfrac{d}{dz} \int_0^z t^{\lambda-1}f(t) dt-\dfrac{\lambda(\lambda+1)}{z^{\lambda+1}}\int_0^z t^{\lambda-1}f(t) dt\\
       &=(\lambda+1) \bigg(\dfrac{f(z)}{z}-\lambda z^{-\lambda-1}\int_0^z t^{\lambda-1}f(t) dt\bigg)\\
       &=\dfrac{(\lambda+1)f(z)-\lambda H_\lambda(z)}{z}.
   \end{align*}
  Consequently, we have
   \begin{equation*}
      \dfrac{f(z)}{H_\lambda(z)}=\dfrac{\lambda+\dfrac{zH_\lambda'(z)}{H_\lambda(z)}}{\lambda+1}.
   \end{equation*}
Next, consider
\begin{align}\label{EQ02T1}
 \dfrac{f'(z)}{H_\lambda'(z)}=\dfrac{1}{z}\dfrac{zf'(z)}{f(z)} \dfrac{f(z)}{H_\lambda(z)} \dfrac{H_\lambda(z)}{H_\lambda'(z)}
    =\dfrac{zf'(z)}{f(z)(\lambda+1)}\left(1+\dfrac{\lambda H_\lambda(z)}{zH_\lambda'(z)}\right).
\end{align}
Since every convex function is starlike of order $1/2$, we have the inequality
     \begin{equation}\label{STARLIKEINEQ}
\bigg|\dfrac{zH_\lambda'(z)}{H_\lambda(z)}\bigg|\geq \real \bigg(\dfrac{zH_\lambda'(z)}{H_\lambda(z)}\bigg)\geq 1/2, \quad z \in \mathbb{D}.
   \end{equation}
   Thus, for each $z \in \mathbb{D}$, observe that
   \begin{equation*}
       \bigg|1+\dfrac{\lambda H_\lambda(z)}{zH_\lambda'(z)}\bigg|\leq 1+\lambda\bigg|\dfrac{H_\lambda(z)}{zH_\lambda'(z)}\bigg|\leq 1+2\lambda.
   \end{equation*}
   Since $\sqrt{x^2+1}-x+1$ is a decreasing function and attains maximum at $x=0$, the inequality in \eqref{INEQ2.1} reduces to
   \begin{equation*}
       \bigg|\dfrac{zf'(z)}{f(z)}\bigg|\leq  \bigg|\dfrac{zf'(z)}{f(z)}-1\bigg|+1<\sqrt{\lambda^2+1}-\lambda+1<2, \quad z \in \mathbb{D}.
   \end{equation*}
  Hence, from \eqref{EQ02T1}, we obtain that
   \begin{align*}
   \bigg|\dfrac{G'(z)}{H_\lambda'(z)}\bigg|&= \dfrac{|\mu|}{\lambda+1}\bigg|\dfrac{zf'(z)}{f(z)}\bigg|\bigg|1+\dfrac{\lambda H_\lambda(z)}{zH_\lambda'(z)}\bigg|\\
   &\leq \dfrac{|\mu|}{\lambda+1}\left(\bigg|\dfrac{zf'(z)}{f(z)}-1\bigg|+1\right)(1+2\lambda)\\
       &\leq \dfrac{2|\mu|(1+2\lambda)}{\lambda+1}<1,
   \end{align*}
   where the last inequality is due to the range of $\mu$ given by $2|\mu|<(\lambda+1)/(2\lambda+1).$ This completes the proof.
   \hfill{$\Box$}
\subsection{\bf Proof of Theorem \ref{T2BER}} 
    First, we observe that
\begin{equation}\label{LAMBDAF}
    \lambda_{F_\lambda}(0)=||(F_\lambda)_z(0)|-|(F_\lambda)_{\overline{z}}(0)||=||(\mathscr{B}_\lambda f)'(0)|-|\mu f'(0)||=|1-|\mu||.
\end{equation}
     Now, for a fixed $0<r<1$, let $z$ and $w$ be distinct points in $\mathbb{D}_r$. By considering the integral through the straight line segment that joins $z$ and $w$ in $\mathbb{D}_r$, and using the value of $\lambda_{F_\lambda}(0)$ from \eqref{LAMBDAF}, we can see that
     \begin{align*}
         |F_\lambda(z)-F_\lambda(w)| &=\bigg|\int_z^w (F_\lambda)_{\zeta} (\zeta) d\zeta +(F_\lambda)_{\overline{\zeta}}(\zeta) d\overline{\zeta}\bigg|
        \\
&=\bigg|\int_z^w\big((\mathscr{B_\lambda}f)'(\zeta)-(\mathscr{B_\lambda}f)'(0) \big)d\zeta +\big(\overline{\mu f'(\zeta)}-\overline{\mu f'(0)} \big)d\overline{\zeta}\\
 & \qquad \qquad \qquad \qquad
 +\int_z^w(\mathscr{B_\lambda}f)'(0) d\zeta +\int_z^w\overline{\mu f'(0)} d\overline{\zeta}\bigg|.
     \end{align*}
     Now observe that
     \begin{equation*}
        \bigg |\int_z^w (\mathscr{B}_\lambda f)'(0) d\zeta+\overline{\mu f'(0)} d\bar{\zeta}\bigg|=|(w-z)+\overline{\mu(w-z)}|\geq |z-w|\lambda_{F_\lambda}(0),
     \end{equation*}
     which implies
    \begin{align*}
        |F_\lambda(z)-F_\lambda(w)| 
        &\geq |z-w|\lambda_{F_\lambda}(0)-\bigg|\int_z^w ((\mathscr{B}_\lambda f)'(\zeta)- (\mathscr{B}_\lambda f)'(0)) d\zeta\bigg| 
  -|\mu|\bigg|\int_z^w (\overline{f'(\zeta)}-\overline{f'(0)}) d\overline{\zeta}\bigg|\\
        &\geq (|z-w|)|1-|\mu||-|z-w|\bigg(\sum_{k=2}^\infty \dfrac{\lambda+1}{\lambda+k}|a_k| k r^{k-1}
        +|\mu|\sum_{k=2}^\infty k|a_k| r^{k-1}\bigg)\\
        &\geq (|z-w|)|1-|\mu||-|z-w|\bigg(\sum_{k=2}^\infty \dfrac{\lambda+1}{\lambda+k}\Psi(k) k r^{k-1}
        +|\mu|\sum_{k=2}^\infty k\Psi(k) r^{k-1}\bigg)\\
        &=|z-w| A_0(r),
        \end{align*}
        where $A_0$ is the function given in \eqref{A0}.
        It can be easily verified that $A_0$ is a strictly decreasing continuous function in $(0,1)$ with $A_0(0)=|1-|\mu||>0$. Moreover, if we take $l=\liminf \Psi(k)$, then from \eqref{conditionpsi}, we can see that there exists $N\in \mathbb{N}$ such that $\Psi(k)\geq l/2$, for all $k\geq N$ and consequently, we have
        \begin{align*}
           \lim_{r\to1^-}\sum_{k=2}^\infty \bigg(\dfrac{\lambda+1}{\lambda+k}+|\mu|\bigg)k\Psi(k)r^{k-1}&\geq \lim_{r\to1^-}|\mu|\sum_{k=2}^\infty k\Psi(k)r^{k-1}\\&\geq \dfrac{|\mu|l}{2} \lim_{r\to 1^-} \bigg(\dfrac{1}{(1-x)^2}-1\bigg),
        \end{align*}
        which diverges to infinity. In other words,  $A_0(r)<0$, for $r$ arbitrarily close to $1$.
        Hence, there exists a constant $r_0$ in $(0,1)$ such that $A_0(r_0)=0$. Consequently, for all $r<r_0$, we have $A_0(r)>0$, and thus for all $z,w \in \mathbb{D}_{r_0}$, we get 
        $$|F_\lambda(z)-F_\lambda(w)|>|z-w|A_0(r)>|z-w|A_0(r_0)=0,$$ which confirms the univalence of $F_\lambda$ in $\mathbb{D}_{r_0}$.

        \medskip

        Next, consider $z \in \mathbb{D}$ such that $|z|=r_0$. Then we have
    \begin{align*}
        |F_\lambda(z)|=|\mathscr{B}_\lambda f(z)+\overline{\mu f(z)}|&=\bigg|z+\overline{\mu z}+\sum_{k=2}^\infty \dfrac{\lambda+1}{\lambda+k} a_k z^k+\overline{\sum_{k=2}^\infty \mu a_k z^k}\bigg|\\
        &\geq|1-|\mu||r_0-\sum_{k=2}^\infty \bigg(\dfrac{\lambda+1}{\lambda+k}+|\mu| \bigg)\Psi(k) r_0^k\\
        &=R_0,
    \end{align*}
    where $R_0$ is as in \eqref{R0}.
    It can be easily verified that $R_0=\int_0^{r_0} A_0(r) dr>0$.

    \medskip

    To prove the sharpness for the case $\mu=0$, consider the function $f_\Psi$ defined by \eqref{fpsi}.
    Since $\Psi$ satisfies the condition \eqref{conditionpsi}, the function $f_{\Psi}$ is analytic in $\mathbb{D}$. Moreover, the corresponding $F_\lambda$ is given by
    \begin{equation*}
        F_\lambda(z)=\mathscr{B}_\lambda f_{\Psi}(z)= z-\sum_{k=2}^\infty \dfrac{\lambda+1}{\lambda+k} \Psi(k) z^k, ~ \text{and}  ~ F_\lambda'(z)=1-\sum_{k=2}^\infty \dfrac{\lambda+1}{\lambda+k} k\Psi(k)  z^{k-1}.
    \end{equation*}
    Since $A_0(r_0)=0$, we get $F_\lambda'(r_0)=0$ and thus $F_\lambda$ is not locally univalent at $r_0$. Furthermore, $F_\lambda(r_0)=R_0$. This concludes the sharpness of the radii $r_0$ and $R_0$. Hence, the proof is completed.

 \hfill{$\Box$}
 \subsection{ Proof of Corollary \ref{C04BER}} Since $f$ satisfies the normalization $f(0)=0=f'(0)-1$ and $|f|\leq M$, from Lemma \ref{L2}, we have the coefficient estimate $|a_k|\leq \sqrt{M^2-1},$ for $k=2,3,\dots$ and hence by taking $\Psi(k)=\sqrt{M^2-1}$ in Theorem \ref{C01BER}, we obtain the desired result. For the case $M=1$, consider the function $f(z)=cz$, where $|c|=1$. The corresponding $F_\lambda$ is given by
 \begin{equation*}
     F_\lambda(z)=\mathscr{B}_\lambda (cz)+\overline{\mu c z}= cz+\overline{\mu cz},
 \end{equation*}
 which is clearly univalent in $\mathbb{D}$ since $|\mu c|=|\mu|\neq |c|=1$. Moreover, if $\mu=0$, we get $F_\lambda$ is a rotation and this gives $\mathscr{B}_\lambda f (\mathbb{D})$ contains the disk $\mathbb{D}$. This completes the proof.
  \hfill{$\Box$}
 \subsection{ Proof of Theorem \ref{T3BER}}  
     First, observe that
     \begin{equation*}
         \lambda_{\mathscr{B}_\lambda f}(0)=||(\mathscr{B}_\lambda h)'(0)|-|(\mathscr{B}_\lambda g)'(0)|| =||h'(0)|-|g'(0)||=\lambda_f(0)=1.
     \end{equation*}
Fix $r \in (0,1)$ and now take distinct points $z$ and $w$ in $\mathbb{D}_r$ and observe that 
\begin{align*}
    |&\mathscr{B}_\lambda f(z)-\mathscr{B}_\lambda f(w)|= \bigg|\int_z^w (\mathscr{B}_\lambda f)_{\zeta}(\zeta)d\zeta +(\mathscr{B}_\lambda f)_{\overline{\zeta}}(\zeta) d\overline{\zeta}\bigg|
    \geq I_1-I_2,
\end{align*}
where 
\begin{equation*}
    I_1:= \bigg|\int_z^w (\mathscr{B}_\lambda h)'(0)d\zeta+\overline{(\mathscr{B}_\lambda g)'(0)} d\overline{\zeta}\bigg|,
\end{equation*}
and 
\begin{equation*}
    I_2:=\bigg|\int_z^w ((\mathscr{B}_\lambda h)'(\zeta) -(\mathscr{B}_\lambda h)'(0)) d\zeta+ \overline{((\mathscr{B}_\lambda g)'(\zeta) -(\mathscr{B}_\lambda g)'(0))} d\overline{\zeta}\bigg|.
\end{equation*}
Simple observations yield
\begin{align}\label{I1BER}
  \nonumber  I_1&=| (\mathscr{B}_\lambda h)'(0)(w-z)+ \overline{(\mathscr{B}_\lambda g)'(0)}(\overline{w-z})|\\
  \nonumber    &=|z-w|| (\mathscr{B}_\lambda h)'(0) e^{i\theta}+ \overline{(\mathscr{B}_\lambda g)'(0)}e^{-i\theta}|\\
\nonumber   & =|z-w|| (\mathscr{B}_\lambda h)'(0) + \overline{(\mathscr{B}_\lambda g)'(0)}e^{-2i\theta}|\\
   &\geq|z-w|\lambda_{\mathscr{B}_\lambda f}(0).
\end{align}
By estimating $I_2$, we obtain that
\begin{align}\label{I2BER}
  \nonumber    I_2&\leq \int_z^w \bigg(|(\mathscr{B}_\lambda h)'(\zeta) -(\mathscr{B}_\lambda h)'(0)|+|(\mathscr{B}_\lambda g)'(\zeta) -(\mathscr{B}_\lambda g)'(0)| \bigg)|d\zeta|\\
 \nonumber   &\leq \int_z^w \bigg(\sum_{k=2}^\infty \dfrac{\lambda+1}{\lambda+k} k|a_k| r^{k-1}+\sum_{k=2}^\infty \dfrac{\lambda+1}{\lambda+k} k|b_k| r^{k-1}\bigg) |d\zeta|\\
    &\leq |z-w| \sum_{k=2}^\infty \dfrac{\lambda+1}{\lambda+k}k \Psi(k) r^{k-1}.
\end{align}
Using the estimates of $I_1$ and $I_2$ from \eqref{I1BER} and \eqref{I2BER} respectively, one can see that
\begin{equation*}
    |\mathscr{B}_\lambda f(z)-\mathscr{B}_\lambda f(w)|\geq |z-w|\bigg(1-\sum_{k=2}^\infty \dfrac{\lambda+1}{\lambda+k} k \Psi(k)r^{k-1}\bigg)=|z-w| A_8(r).
\end{equation*}
We can see that $A_8$ is a continuous function in $(0,1)$ with $A_8(0)=1$. As in the case of Theorem \ref{T2BER}, there exists $N\in \mathbb{N}$ such that for all $k\geq N$, we have
\begin{equation}\label{I3BER}
    \Psi(k)\geq \dfrac{l}{2}, \quad l=\liminf_{k\to\infty} \Psi(k).
\end{equation}
Since, $k/(\lambda+k)$ goes to $1$, there exists $N_0 \in \mathbb{N}$ such that 
\begin{equation}\label{I4BER}
    \dfrac{k}{\lambda+k} \geq \dfrac{1}{2}, \quad k\geq N_0.
\end{equation}
By taking $N_1=\max(N,N_0)$ and combining \eqref{I3BER} and \eqref{I4BER} to obtain
\begin{align*}
    \lim_{r\to1^-} \sum_{k=2}^\infty \dfrac{\lambda+1}{\lambda+k} k \Psi(k) r^{k-1}\geq \lim_{r \to 1^{-}} \dfrac{l(\lambda+1)}{4} \sum_{k=N_1}^\infty r^{k-1}=\dfrac{l(\lambda+1)}{4} \lim_{r \to 1^{-}} \dfrac{r^{N_1-1}}{1-r},
\end{align*}
which diverges to infinity. This implies that $A_8(r)<0$ for $r$ arbitrarily close to $1$.
Moreover, for all $r \in (0,1)$, we have
\begin{equation*}
    A_8'(r)=- \sum_{k=2}^\infty \dfrac{\lambda+1}{\lambda+k}
k(k-1) \Psi(k) r^{k-2}<0,\end{equation*}
which implies $A_8$ is strictly decreasing in $(0,1)$. Consequently, there exists a unique constant $r_8 \in (0,1)$ such that $A_8(r_8)=0$ and for all $r<r_8$, we have $A_8(r)>0$. That is, for all $z\neq w\in \mathbb{D}_{r_8}$, we get $|\mathscr{B}_\lambda f(z)-\mathscr{B}_\lambda f(w)|> 0.$ This proves the univalence of $\mathscr{B}_\lambda f $ in the disk $\mathbb{D}_{r_8}$.

\medskip

Next, consider $|z|=r_8$ and since $\mathscr{B}_\lambda f(0)=0$, it is easy to write
\begin{align*}
    |\mathscr{B}_\lambda f(z)|&=\bigg|a_1z+\overline{b_1z}+\sum_{k=2}^\infty \dfrac{\lambda+1}{\lambda+k} a_k z^k +\overline{\sum_{k=2}^\infty \dfrac{\lambda+1}{\lambda+k} b_k z^k}\bigg|\\
    &\geq |a_1z+\overline{b_1z}|-\sum_{k=2}^\infty \dfrac{\lambda+1}{\lambda+k} (|a_k|+|b_k|)r_8^k\\
    &\geq r_8 - \sum_{k=2}^\infty \dfrac{\lambda+1}{\lambda+k} \Psi(k)r_8^k=R_8.
\end{align*}
Since $R_8=\int_0^{r_8} A_8(r) dr$, we get $R_8>0$. 

\medskip

To prove the sharpness, consider the function $g_\Psi$ defined in \eqref{GPSI}.
Clearly, $g_\Psi$ is a harmonic function in $\mathbb{D}$ that satisfies the coefficient hypothesis and also $\lambda_{g_\Psi}(0)=1$. Moreover, we have
\begin{equation*}
    \mathscr{B}_\lambda g_\Psi(z)=z-\dfrac{1}{2}\bigg(\sum_{k=2}^\infty \dfrac{\lambda+1}{\lambda+k} \Psi(k)z^k+\overline{\sum_{k=2}^\infty \dfrac{\lambda+1}{\lambda+k} \Psi(k) z^k}\bigg).
\end{equation*}
Now, simple computations give
\begin{align*}
    |J_{\mathscr{B}_\lambda g_\Psi}(r)|&=\bigg|\bigg|1-\dfrac{1}{2}\sum_{k=2}^\infty \dfrac{\lambda+1}{\lambda+k} k\Psi(k)r^{k-1}\bigg|^2-\bigg|\dfrac{1}{2}\sum_{k=2}^\infty \dfrac{\lambda+1}{\lambda+k} k\Psi(k)r^{k-1}\bigg|^2\bigg|\\
    &= \bigg|\bigg(\bigg|1-\dfrac{1}{2}\sum_{k=2}^\infty \dfrac{\lambda+1}{\lambda+k} k\Psi(k)r^{k-1}\bigg|+\bigg|\dfrac{1}{2}\sum_{k=2}^\infty \dfrac{\lambda+1}{\lambda+k} k \Psi(k)r^{k-1}\bigg|\bigg)\\& \qquad \qquad\times \bigg|\bigg(\bigg|1-\dfrac{1}{2}\sum_{k=2}^\infty \dfrac{\lambda+1}{\lambda+k} k\Psi(k)r^{k-1}\bigg|-\bigg|\dfrac{1}{2}\sum_{k=2}^\infty \dfrac{\lambda+1}{\lambda+k} k \Psi(k)r^{k-1}\bigg|\bigg)\bigg|\\
    &\leq\bigg|\bigg(\bigg|1-\dfrac{1}{2}\sum_{k=2}^\infty \dfrac{\lambda+1}{\lambda+k} k\Psi(k)r^{k-1}\bigg|+\bigg|\dfrac{1}{2}\sum_{k=2}^\infty \dfrac{\lambda+1}{\lambda+k} k\Psi(k)r^{k-1}\bigg|\bigg) A_6(r)\bigg|,
\end{align*}
which implies $J_{\mathscr{B}_\lambda g_\Psi}(r_8)=0$. Furthermore, $\mathscr{B}_\lambda g_\Psi(r_8)=R_8$. This establishes the sharpness of $r_8$ and $R_8$, thereby completing the proof.
 \hfill{$\Box$}
 \subsection{\bf Proof of Theorem \ref{T1CES}}
First, we note that 
\begin{align}
  \nonumber  \lambda_{\mathscr{C}f}(0)&=||(\mathscr{C}h)'(0)|-|(\mathscr{C}g)'(0)||
 =\dfrac{1}{2}||h'(0)|-|g'(0)||=\dfrac{\lambda_f(0)}{2}=\dfrac{1}{2}.
\end{align}
    Now assume $r<1$ and fix $z\neq w \in \mathbb{D}_r$. By using the coefficient estimates, we have
    \begin{align*}
       |\mathscr{C}f(z)-\mathscr{C}f(w)|   \nonumber  &= \bigg|\int_z^w (\mathscr{C}f)_{\zeta}(\zeta) d\zeta+(\mathscr{C}f)_{\bar{\zeta}}(\zeta) d\bar{\zeta}\bigg|\\
      \nonumber  &=\bigg|\int_z^w ((\mathscr{C}f)_{\zeta}(\zeta)-(\mathscr{C}f)_{\zeta}(0) )d\zeta\\
      & \qquad +\int_z^w((\mathscr{C}f)_{\bar{\zeta}}(\zeta) -(\mathscr{C}f)_{\bar{\zeta}}(0)) d\bar{\zeta}+\int_z^w(\mathscr{C}f)_{\zeta}(0)d\zeta+\int_z^w(\mathscr{C}f)_{\bar{\zeta}}(0)d\bar{\zeta}\bigg|\\
       &\geq |z-w|\bigg(\lambda_{\mathscr{C}f}(0) - \sum_{k=2}^\infty \dfrac{k}{k+1} \sum_{n=1}^k (|a_n|+|b_n|) r^{k-1}\bigg)\\
    &\geq |z-w| \bigg(\dfrac{1}{2}-\sum_{k=2}^\infty \dfrac{k}{k+1} \sum_{n=1}^k \Psi(n) r^{k-1}\bigg)\\&=|z-w|B_1(r),
    \end{align*}
    where $B_1$ is as in \eqref{B3}.
 By simple computations, for all $r \in (0,1)$, we have 
 \begin{equation*}
     B_1'(r)=-\sum_{k=2}^\infty \dfrac{k(k-1)}{k+1} \sum_{n=1}^k \Psi(n) r^{k-2}<0.
 \end{equation*}
That is, $B_1$ is  strictly decreasing on $(0,1)$. Moreover, \eqref{conditionpsi} guarantees the continuity of $B_1$ in $(0,1)$ along with $ B_1(0)=1/2>0$. Also, since $l=\liminf \Psi(k)>0$, there exists $N\in \mathbb{N}$ such that $\Psi(k)\geq l/2$, for all $k\geq N$. Consequently, for all $k\geq 2$, we have
\begin{equation*}
   \dfrac{k}{k+1} \sum_{n=1}^k \Psi(n)\geq \dfrac{k}{k+1}\sum_{n=N}^k \Psi(n) \geq \dfrac{l(k-N+1)k}{2(k+1)}\geq  \dfrac{lk}{2(k+1)}\geq \dfrac{l}{4},
\end{equation*}
which implies
\begin{equation*}
    \lim_{r \to 1^-} \sum_{k=2}^\infty \dfrac{k}{k+1} \sum_{n=1}^k \Psi(n) r^{k-1} \geq \dfrac{l}{4}\lim_{r \to 1^-} \sum_{k=2}^\infty r^{k-1}=\dfrac{l}{4}\lim_{r \to 1^-} \dfrac{r}{1-r}=\infty.
\end{equation*}
That is $B_1(r)<0$ for $r$ arbitrarily close to $1$. 
As a result, there exists a constant $\xi_1 \in (0,1)$ such that $B_1(\xi_1)>0$ for all $r< \xi_1$. In other words, $|\mathscr{C}f(z)-\mathscr{C}f(w)|>0$ for all $z\neq w \in \mathbb{D}_{\xi_1}$, which implies $f$ is univalent in the disk $\mathbb{D}_{\xi_1}$.

 \medskip

 Next, consider $z \in \mathbb{D}$ with $|z|=\xi_1$ and thus we have
 \begin{align*}
     |\mathscr{C}f(z)| &\geq \dfrac{\xi_1}{2}-\sum_{k=2}^\infty \dfrac{1}{k+1} \sum_{n=1}^k (|a_n|+|b_n|) \xi_1^k\\
     &\geq  \dfrac{\xi_1}{2}-\sum_{k=2}^\infty \dfrac{1}{k+1}\sum_{n=1}^k \Psi(n) \xi_1^k=\varrho_1,
 \end{align*}
 where $\varrho_1$ is as in \eqref{RHO3}.
 This completes the proof.
   \hfill{$\Box$}

\subsection{Proof of Corollary \ref{CO2CES}} Since $|f|\leq M$, use the coefficient estimate as in Lemma \ref{L2} so that we can take $\Psi(k)=\sqrt{2(M^2-1)}$ in Theorem \ref{T1CES} for the case of $M>1$. Now if $M=1$, from Lemma \ref{L2}, we have $f$ is of the form $f(z)=cz$ or $f(z)=\overline{cz}$, with $|c|=1$. The corresponding Ces\`aro transform is given by
\begin{equation*}
    \mathscr{C}f(z)=-c \bigg(\dfrac{\log(1-z)}{z}+1\bigg) ~ \text{or}~  \mathscr{C}f(z)=\overline{-c \bigg(\dfrac{\log(1-z)}{z}+1\bigg)}.
\end{equation*}
It is interesting to observe the relation
\begin{equation*}
    \dfrac{1}{2}\mathscr{L}\bigg(\dfrac{f(z)}{1-z}\bigg)=\dfrac{1}{z}\int_0^z \dfrac{f(t)}{1-t} dt=\int_0^1 \dfrac{f(tz)}{1-tz} dt=\mathscr{C}f(z),
\end{equation*}
where $\mathscr{L}$ is the Libera operator. From \cite[Thoerem 1]{LI65}, we have that the Libera transform of a starlike function is again starlike. if we take $f(z)=cz$, we get
\begin{equation*}
    \dfrac{f(z)}{1-z}=c\dfrac{z}{1-z},
\end{equation*}
which is clearly a starlike function. Thus, we have the corresponding Libera transform $2\mathscr{C}f$ is starlike in $\mathbb{D}$. That is the function
\begin{equation*}
    -c \bigg(\dfrac{\log(1-z)}{z}+1\bigg)
\end{equation*}
is starlike and hence univalent in $\mathbb{D}$. If we consider the conjugate of the same function, univalency follows immediately.

\medskip

Now, if we take $|z|=1$, using Lemma \ref{minlog}, we can see that
\begin{align*}
    |\mathscr{C}f(z)|&=\bigg|\dfrac{\log(1-z)}{z}+1\bigg|=|\log(1-z)+z|\geq 1-\log 2,
\end{align*}
which completes the proof.
      \hfill{$\Box$}

\subsection{Proof of Theorem \ref{T1VOL}}
        Since $a_0=1$ and $b_0=0$, we get $\lambda_{\mathscr{V}_\phi f}(0)=1$. For any distinct points $z$ and $w$ in $\mathbb{D}_r$, where $r \in (0,1)$, we have
    \begin{align}\label{INEQ1VOLT}
  \nonumber      |\mathscr{V}_\phi f (z)-\mathscr{V}_\phi f(w)| &=\bigg|\int_z^w(\mathscr{V}_\phi h)'(\zeta)d\zeta+(\mathscr{V}_\phi g)'(\zeta) d\overline{\zeta}\bigg|\\
  \nonumber      &\geq \lambda_{\mathscr{V}_\phi f}(0)|z-w|-\bigg|\int_z^w \sum_{k=2}^\infty \bigg(c_k+\dfrac{1}{k}\bigg(a_{k-1}+\sum_{n=1}^{k-2}(k-n) a_n c_{k-n}\bigg)\bigg)k\zeta^{k-1} d\zeta\\
  \nonumber      &\qquad \qquad \qquad  \qquad   +\int_z^w\overline{\sum_{k=2}^\infty 
         \bigg(b_{k-1}+\sum_{n=1}^{k-2}(k-n) b_n c_{k-n}\bigg)\zeta^{k-1}} d\zeta\bigg| \\
    \nonumber     &\geq |z-w|\bigg(1-\sum_{k=2}^\infty |c_k|kr^{k-1}\bigg)-\int_z^w \sum_{k=2}^\infty (|a_{k-1}|+|b_{k-1}|) |\zeta|^{k-1} |d\zeta|\\
        &\qquad \qquad \qquad \qquad-\int_z^w \sum_{k=2}^\infty \sum_{n=1}^{k-2} (k-n) |c_{k-n}|(|a_n|+|b_n|)|\zeta|^{k-1}|d\zeta|.
 \end{align}
 Since $\Phi$ is bounded above by $M$, by using Lemma \eqref{L2}, we have
 \begin{equation}\label{ckineq}
     |c_k|\leq \sqrt{M^2-1}, \quad k=1,2,\dots.
 \end{equation}
 Using \eqref{ckineq} along with hypothesis $|a_k|+|b_k|\leq \Psi(k)$, the inequality in \eqref{INEQ1VOLT} reduces to
 \begin{align}
 |\mathscr{V}_\phi f (z)-\mathscr{V}_\phi f(w)|\nonumber &\geq |z-w|\bigg(1-\sum_{k=2}^\infty \bigg(\sqrt{M^2-1}k +\Psi(k-1) \\
\nonumber& \qquad\qquad \qquad \qquad +\sqrt{M^2-1}\sum_{n=1}^{k-2}(k-n) \Psi(n) \bigg) r^{k-1}\bigg)\\
&=|z-w| P_1(r).
    \end{align}
From \eqref{conditionpsi}, for $\epsilon>0$, there exists $N\in \mathbb{N}$ such that 
\begin{equation}\label{limsupcondvolt}
    \Psi(n)\leq (1+\epsilon)^n, \quad n\geq N,
\end{equation}
which implies
\begin{align*}
    \sum_{n=1}^{k-2}(k-n)\Psi(n)&=\sum_{n=1}^{N-1} (k-n) \Psi(n)+\sum_{n=N}^{k-2} (k-n) \Psi(n)\\
    &\leq \sum_{n=1}^{N-1}k\Psi(n)+\sum_{n=N}^{k-2} k(1+\epsilon)^n\\
    &\leq kS_N+\sum_{n=N}^{k-2}k(1+\epsilon)^k\\
    &\leq kS_N+k^2(1+\epsilon)^k,
\end{align*}
where $S_N$ is independent of $k$ and $k\geq N+2$.
Consequently, we get
\begin{align*}
    \limsup _{k\to \infty}\bigg(  \sum_{n=1}^{k-2}(k-n)\Psi(n)\bigg)^{1/k}&\leq  \limsup _{k\to \infty}\bigg(kS_N+k^2(1+\epsilon)^k\bigg)^{1/k}\\
    &\leq  \limsup _{k\to \infty}  2^{1/k}\max\bigg\{(kS_N)^{1/k}, (k^2(1+\epsilon)^k)^{1/k}\bigg\}\\&\leq 1+\epsilon.
\end{align*}
Using $\limsup \Psi(k)^{1/k}=1$, we can see that $\sum_{k=2}^\infty \Psi(k-1) r^{k-1}$ is also convergent in $\mathbb{D}$. From all these facts, one can verify that
$P_1$ is a continuous function in $(0,1)$ with $ P_1(0)=1$.
Moreover, we have $P_1'(r)<0$ for all $r\in (0,1)$, which implies $P_1$ is strictly decreasing on $(0,1)$.
Now observe that
    \begin{align*}
 \lim_{r\to 1^-}  \sum_{k=2}^\infty \bigg(\sqrt{M^2-1}k +\Psi(k-1) +\sqrt{M^2-1}\sum_{n=1}^{k-2}(k-n) \Psi(n) \bigg) r^{k-1}  & \geq   \sqrt{M^2-1} \lim_{r\to 1^-}\sum_{k=2}^\infty kr^{k-1}\\
 &= \lim_{r\to 1^-}\dfrac{\sqrt{M^2-1}r(2-r)}{(1-r)^2}\\
 &=\infty,
    \end{align*}
which gives the existence of a constant $\eta_1\in (0,1)$ such that $P_1(\eta_1)=0$ and consequently, $\mathscr{V}_\phi f$ is univalent in the disk $\mathbb{D}_{\eta_1}$.

\medskip

Now, take $|z|=\eta_1$ and we can easily verify that
\begin{align*}
      |\mathscr{V}_\phi f(z)|&\geq \eta_1-\bigg|\sum_{k=2}^\infty \bigg(c_k+\dfrac{1}{k}\bigg(a_{k-1}+\sum_{n=1}^{k-2}(k-n)a_nc_{k-n}\bigg) \bigg) z^k\\
             & \qquad \qquad \qquad+\overline{\sum_{k=2}^\infty \bigg(\dfrac{1}{k}\bigg(b_{k-1}+\sum_{n=1}^{k-2}(k-n)b_nc_{k-n}\bigg) \bigg) z^k}\bigg|\\
             &\geq \eta_1-\sqrt{M^2-1}\sum_{k=2}^\infty \eta_1^k -\sum_{k=2}^\infty \dfrac{1}{k} \Psi(k-1) \eta_1^k -\sqrt{M^2-1}\sum_{k=2}^\infty \sum_{n=1}^{k-2} (k-n) \Psi(n) \eta_1^k\\
             &=\zeta_1.
\end{align*}
This completes the proof.
  \hfill{$\Box$}
   \subsection{Proof of Corollary \ref{CO2VOL}} First we observe that if $|f(z)|\leq M$, where $f$ is the function given by \eqref{ftaylorvolt}, then
    \begin{equation*}
        1+\sum_{k=1}^\infty (|a_k|^2+|b_k|^2) r^{2k}=\dfrac{1}{2\pi} \int_0^{2\pi} |f(re^{i\theta})|^2 d\theta \leq M^2.
    \end{equation*}
    Applying $ r \to 1^-$ and rearranging the terms, we get
    \begin{equation*}
        |a_k|^2+|b_k|^2 \leq M^2-1, \quad k=1,2,\dots,
    \end{equation*}
   which implies $M=1$ gives $f\equiv 1$ on $\mathbb{D}$. For $M,\Lambda>1$, the result follows immediately from Theorem \ref{T1VOL} by taking $\Psi(k)=\sqrt{2(M^2-1)}$. 
   Now, if $M=1=\Lambda$, we have $f\equiv 1$ and using Lemma \ref{L2} directly implies  $\phi=cz$ on $\mathbb{D}$, where $|c|=1$. Thus, we get
   $\mathscr{V}_\phi f (z)=z$, for all $z \in \mathbb{D}$, which completes the proof.
   \subsection{\bf Proof of Theorem \ref{T1HOR}}
   First, we need to construct a series representation for $\mathscr{H}_\gamma f$ for $\gamma \in \mathbb{N}$. Observe that for the analytic function $h$, using the finite Cauchy product formula, we have
   \begin{equation*}
       h'(t)^\gamma = \bigg(\sum_{k=1}^\infty k a_k t^{k-1}\bigg)^\gamma = \bigg(\sum_{k=0}^\infty (k+1) a_{k+1} t^k\bigg)^\gamma=\sum_{k=0}^\infty \sum_{k_1+\dots k_\gamma=k} \prod_{j=1}^\gamma (k_{j}+1)a_{k_j +1} t^k,
   \end{equation*}
   and similarly for $g$, we have
   \begin{equation*}
       g'(t)^\gamma=\sum_{k=0}^\infty \sum_{k_1+\dots k_\gamma=k} \prod_{j=1}^\gamma (k_{j}+1)b_{k_j +1} t^k,
   \end{equation*}
   which gives
    \begin{align}\label{HOR}
   \nonumber     \mathscr{H}_\gamma f (z)&:= \int_0^z h'(t) ^\gamma dt+\overline{\int_0^z g'(t)^\gamma dt}\\
        &=\sum_{k=0}^\infty \sum_{k_1+\dots k_j=k}\prod_{j=1}^\gamma (k_j+1) a_{k_j+1} \dfrac{z^{k+1}}{k+1}+ \overline{\sum_{k=0}^\infty \sum_{k_1+\dots k_j=k}\prod_{j=1}^\gamma (k_j+1) b_{k_j+1} \dfrac{z^{k+1}}{k+1}}, \quad z \in \mathbb{D}.
    \end{align} 
     For $0<r<1$, choose distinct points $z,w \in \mathbb{D}_r$. We obtain that
    \begin{align}\label{INEQ3.1}
   \nonumber    | \mathscr{H}_\gamma f(z)-\mathscr{H}_\gamma f(w)|
      & =\bigg|\int_z^w ((\mathscr{H}_\gamma h)'(\zeta)-(\mathscr{H}_\gamma h)'(0)) d\zeta\\
  \nonumber     &+\int_z^w((\mathscr{H}_\gamma g)'(\zeta)-(\mathscr{H}_\gamma g)'(0))d\overline{\zeta}+\int_z^w(\mathscr{H}_\gamma f)'(0) d\zeta +\int_z^w(\mathscr{H}_\gamma g)'(0) d\overline{\zeta}\bigg|\\
       &\geq \lambda_{\mathscr{H}_\gamma f}(0)|z-w| -\sum_{k=1}^\infty \sum_{k_1+\dots k_\gamma=k}\prod_{j=1}^\gamma (k_j+1) (|a_{k_j+1}|+|b_{k_j+1}|) r^k.
    \end{align}
It is simple to observe
    \begin{align*}
        \lambda_{\mathscr{H}_\gamma f}(0)&=||(\mathscr{H}_\gamma h)'(0)|-|(\mathscr{H}_\gamma g)'(0)||
        = ||h'(0)^\gamma|-|g'(0)^\gamma||=||a_1|^\gamma-|b_1|^\gamma|.
    \end{align*}
    Finding a lower bound for $\lambda_{\mathscr{H}_\gamma f} (0)$ under the constraint $\lambda_f(0)=1$ is same as the optimization problem of minimizing $|x^\gamma -y^\gamma|$ subject to the constraint $|x-y|=1$, with $x$ and $y$ taking non-negative. Without loss of generality, it is required to find the minimum of $ \phi(y)=(y+1)^\gamma -y^\gamma$. Since the map $t \to t^x$ is increasing for all $x,t\geq 0$, we have 
    \begin{equation*}
        \phi'(y)=\gamma((y+1)^{\gamma-1}-y^{\gamma-1}) \geq 0 ~ \implies \phi(y) \geq \phi(0)=1,
    \end{equation*}
    which gives $\lambda_{\mathscr{H}_\gamma f}(0)\geq 1$. Along with this, using the bound $|a_k|+|b_k|\leq \psi(K)$, the inequality in \eqref{INEQ3.1} reduces to
    \begin{align*}
        | \mathscr{H}_\gamma f(z)-\mathscr{H}_\gamma f(w)|
      & \geq |z-w|\bigg( 1-  \sum_{k=1}^\infty \sum_{k_1+\dots k_\gamma=k}\prod_{j=1}^\gamma (k_j+1) \Psi(k_j+1) r^k\bigg)\\
      &=|z-w| Q_1(r).
    \end{align*}
   Now observe that
    \begin{equation*}
         \sum_{k=1}^\infty \sum_{k_1+\dots k_\gamma=k}\prod_{j=1}^\gamma (k_j+1) \Psi(k_j+1) r^k=\bigg(\sum_{k=1}^\infty (k+1) \Psi(k+1) r^k\bigg)^\gamma,
    \end{equation*}
    and 
    \begin{equation*}
        \limsup_{k\to \infty} ((k+1) \Psi(k+1) )^{1/k}=\limsup_{k\to \infty} (k+1)^{1/k} \limsup_{k\to \infty}(\Psi(k+1) )^{1/k}=1.
    \end{equation*}
    Thus we can easily say that $Q_1$ is a continuous function on $(0,1)$ with $  Q_1(0)=1$. On the other hand, we have 
    \begin{align*}
     \lim_{r\to 1^-}   \sum_{k=1}^\infty (k+1) \Psi(k+1) r^k &\geq  \dfrac{l}{2}\lim_{r\to 1^-}\left(\sum_{k=N}^\infty (k+1) r^k\right)\\
        &= \dfrac{l}{2}\lim_{r\to 1^-}\left(\dfrac{r^N((N+1)-Nr)}{2(1-r)^2}\right)\\
        &=\infty,
    \end{align*}
    which implies
    \begin{equation*}
       \lim_{r\to 1^-} \bigg(  \sum_{k=1}^\infty \sum_{k_1+\dots k_\gamma=k}\prod_{j=1}^\gamma (k_j+1) \Psi(k_j+1) r^k\bigg)= \lim_{r\to 1^-}  \bigg( \sum_{k=1}^\infty (k+1) \Psi(k+1) r^k   \bigg)^\gamma=\infty.
    \end{equation*}
    Moreover, for all $r \in (0,1)$ we have 
    \begin{equation*}
        Q_1'(r)
        =-\sum_{k=1}^\infty k \sum_{k_1+\dots k_j=k}\prod_{j=1}^k (k_j+1) \Psi(k_j+1) r^{k-1}<0,
    \end{equation*}
    which implies $Q_1$ is strictly decreasing on $(0,1)$. From all these facts, we can say that there exists a constant $\rho_1 \in (0,1)$ such that $Q_1(\rho_1)=0$ and consequently, for all $z \in \mathbb{D}_{\rho_1}$, we get $\mathscr{H}_\gamma f$ is univalent.

    \medskip

    Next, consider $z \in \mathbb{D}$ with $|z|=\rho_1$. Thus we get
    \begin{align*}
        |\mathscr{H}_\gamma f(z)|&=\bigg|\sum_{k=0}^\infty \sum_{k_1+\dots k_j=k}\prod_{j=1}^k (k_j+1) a_{k_j+1} \dfrac{z^{k+1}}{k+1}+\overline{\sum_{k=0}^\infty \sum_{k_1+\dots k_j=k}\prod_{j=1}^k (k_j+1) b_{k_j+1} \dfrac{z^{k+1}}{k+1}}\bigg|\\
        &\geq \lambda_{\mathscr{H}_\gamma f}(0) \rho_1- \sum_{k=1}^\infty\sum_{k_1+\dots k_\gamma=k}\prod_{j=1}^\gamma (k_j+1) \Psi(k_j+1)\dfrac{\rho_1^{k+1}}{k+1}\\
        &\geq  \rho_1- \sum_{k=1}^\infty\sum_{k_1+\dots k_\gamma=k}\prod_{j=1}^\gamma (k_j+1) \Psi(k_j+1)\dfrac{\rho_1^{k+1}}{k+1},
    \end{align*}
    where the last inequality is due to the fact that $\lambda_{\mathscr{H}_\gamma f}(0)\geq 1$.
    Hence, the proof is completed.
\hfill{$\Box$}
\subsection{Proof of Corollary \ref{CO1HOR}} For $M>1$, we take $\Psi(k)=\sqrt{2(M^2-1)}$ in Theorem \ref{T2HOR} so that we obtain the desired radii $\rho_3$ and $\delta_3$.  For the case $M=1$, from Lemma \ref{L2}, we have $f=cz$ or $\overline{cz}$, for some $|c|=1$. Consequently,
\begin{equation*}
    \mathscr{H}_\gamma f(z)=\int_0^z c^\gamma dt =c^\gamma z, ~\text{or} ~ \overline{c^\gamma z}.
\end{equation*}
This gives $\mathscr{H}_\gamma f$ is univalent in $\mathbb{D}$ and $\mathbb{D}=\mathscr{H}_\gamma f(\mathbb{D})$. This completes the proof.
\hfill{$\Box$}

\bigskip

	\noindent 
{\bf Acknowledgement.} The work of the second author is supported by an INSPIRE fellowship of the Department of Science and Technology, Govt. of India (DST/INSPIRE Fellowship/2021/IF210612).

\subsection*{Conflict of Interests}
The authors declare that there is no conflict of interest regarding the publication of this paper.

\subsection*{Data Availability Statement}
The authors declare that this research is purely theoretical and is not associated with any data.

\end{document}